\documentclass[11pt]{article}
\usepackage[T1]{fontenc}
\usepackage[utf8]{inputenc}
\usepackage{lmodern}
\usepackage[margin=1in]{geometry}
\usepackage{amsmath,amssymb,amsthm,mathtools}
\usepackage{booktabs,array,microtype}
\usepackage[colorlinks=true,linkcolor=blue,citecolor=blue,urlcolor=blue]{hyperref}
\hypersetup{pdftitle={Discrete Novikov-Whitehead formulas},
pdfauthor={Oleg R. Musin},pdfsubject={Generalized Hopf invariants, integral periods, and torsion in homotopy groups}}
\usepackage{enumitem}
\setlist{itemsep=3pt,topsep=5pt}
\newtheorem{theorem}{Theorem}
\newtheorem{proposition}[theorem]{Proposition}
\newtheorem{lemma}[theorem]{Lemma}

\theoremstyle{definition}

\newtheorem{example}[theorem]{Example}
\newtheorem{remark}{Remark}[section]
\newcommand{\Q}{\mathbb Q}
\newcommand{\F}{\mathbb F_2}
\DeclareMathOperator{\Sq}{Sq}
\newcommand{\Z}{\mathbb Z}
\newcommand{\PL}{A_{\mathrm{PL}}}
\newcommand{\dd}{\mathrm d}
\newcommand{\sm}{\smile}
\newcommand{\pair}[2]{\left\langle #1,#2\right\rangle}
\newcommand{\Pcal}{\mathcal P}
\newcommand{\Hcal}{\mathcal H}
\newcommand{\id}{\operatorname{id}}
\newcommand{\Tor}{\operatorname{Tor}}
\DeclareMathOperator{\Hom}{Hom}
\title{Discrete Novikov--Whitehead formulas}
\author{Oleg R. Musin}
\date{}

\begin{document}
\maketitle
\begin{abstract}
We construct discrete Novikov--Whitehead formulas for generalized
Hopf invariants by solving successive simplicial coboundary
equations and evaluating a final cocycle. We prove independence
of choices and exact agreement with the prescribed rational
homotopy periods. For every simply connected finite
two-dimensional complex $L$, integral periods and mod-two
functional squares give explicit complete coordinates on
$\pi_4(L)$. In particular, two integer and three binary invariants
classify maps $S^4\to S^2\vee S^2$, including all three torsion
summands. A circle-bundle interpretation determines the mixed
normalization. For $Y_n=S^2\cup_{n\eta}e^4$, $n\ge1$, we construct
a mod-$n$ invariant identifying $\pi_3(Y_n)$ with $\Z/n$ and,
for even $n$, a mod-two
invariant detecting $\pi_4(Y_n)$ through a bundle lift. A primitive
degree-five period $h_n$ and a cubic period $q_n$ satisfy
$q_n=nh_n$, exhibiting the dependence of integral normalization
on $n$. We also determine the integral bar-period lattice for
wedges of two-spheres. Finally, an integral primitive operator
gives linear arithmetic evaluation of fixed formulas on a supplied
shelling.
\end{abstract}

\section{Introduction}
A \emph{generalized Hopf invariant}, or \emph{homotopy period},
assigns to a sphere map $f:S^m\to X$ a number obtained by pulling
back fixed target data, taking successive primitives, and
evaluating a final cocycle on $[S^m]$. In the classical analytic
description the target data are differential forms and the final
evaluation is an integral. The compatibility conditions must make
the result independent of all primitive choices. Rational periods
are linear functionals on rational homotopy groups.

The aim of this paper is to give exact simplicial formulas that
retain integral normalizations and admit finite-coefficient
refinements detecting torsion. We call them \emph{discrete
Novikov--Whitehead formulas}: successive primitive integrals are
replaced by finite coboundary equations and local cochain
evaluations. The principal application is a complete system of
fourth-homotopy coordinates for simply connected finite
two-dimensional complexes.

\subsection{Whitehead's integral formula}
For $f:S^{2n-1}\to S^n$, $n\ge2$, and a closed $n$-form $\omega$
of integral one, Whitehead's formula is \cite{Whitehead}
\begin{equation}\label{eq:classical-form}
 \dd\theta=f^*\omega,\qquad
 H(f)=\int_{S^{2n-1}}\theta\wedge f^*\omega.
\end{equation}
For an ordered simplicial map $f:K\to S^n$, its cochain version is
\begin{equation}\label{eq:classical-cochain}
 A=f^*a,\qquad\delta u=A,\qquad H(f)=\pair{u\sm A}{[K]},
\end{equation}
where $a$ is a normalized integral cocycle, $K$ triangulates the
source sphere, and $\sm$ is the Alexander--Whitney product.
Compatible vertex orders make pullback multiplicative. Thus one
coboundary solve and one evaluation suffice. Musin and Shamazov
\cite{MS} describe the linear system and its freedom of choice.

\subsection{Novikov's analytic generalized Hopf invariant}
\label{subsec:novikov-introduction}
Novikov \cite{Novikov} extends this analytic description to maps
$S^{q+1}\to M$ with $M$ simply connected. Using Sullivan's minimal
models, he constructs successive primitive expressions and studies
their rigidity under deformation of the geometric realization.
This is stronger than independence of primitives for a fixed
realization. He acknowledges Sullivan's earlier formulation of
homotopy periods \cite[\S11]{Sullivan}.

We use \emph{Novikov--Whitehead integral formula} for this
extension of Whitehead's construction. Section~\ref{sec:novikov}
identifies two of Novikov's degree-four expressions with our
normalized integral periods. The general discrete construction
works with a specified finite primitive formula; the realization
changes covered by its invariance statement are discussed in
Section~\ref{sec:questions}.

\subsection{The scheme and the main results}
The common discrete scheme is
\begin{equation}\label{eq:scheme}
 \delta b_j=G_j(f^*a_1,\ldots;b_1,\ldots,b_{j-1}),\qquad
 \Hcal(f)=\pair{Z(f^*a_1,\ldots;b_1,\ldots,b_s)}{[K]}.
\end{equation}
Target relations make each right-hand side closed and the final
evaluation invariant. General commutative formulas require the
Whitney--Dupont correction on polynomial forms. For
two-dimensional targets, strict dimensional vanishings give
short integral and mod-two formulas on ordinary cochains.

\paragraph{Existence, invariance, and freedom of primitives.}
Every prescribed admissible rational formula has an exact discrete
realization, invariant under primitive choices, homotopy, and
subdivision (Lemma~\ref{lem:cylinder} and
Proposition~\ref{thm:main-general}). Its intermediate equations
are consistent; integral right-hand sides on a sphere admit
integral solutions (Lemma~\ref{lem:linear}).
Theorem~\ref{thm:choices-dimension} determines their affine
dimensions. For example, the first two primitive degrees have
$f_0-1$ and $f_1-f_0+1$ rational parameters, where $f_0,f_1$ count
vertices and edges. The four-equation integral wedge system has
$2f_1$ free parameters, but its invariant values are unique.

\paragraph{Complete coordinates for two-dimensional targets.}
For every simply connected finite two-dimensional complex $L$
with $\operatorname{rank}H_2(L;\Z)=r$, our integral and binary
formulas give an isomorphism
\[
 \pi_4(L)\xrightarrow{\cong}
 \Z^{(r^3-r)/3}\oplus(\Z/2)^{r(r+1)/2}
\]
(Theorems~\ref{thm:many-spheres} and \ref{wedge:thm:main}).
Choose integral cocycles $a_i$ representing a basis of
$H^2(L;\Z)$. The integer periods have the form
\[
 \delta u_i=f^*a_i,\qquad \delta p_{ij}=u_i\sm f^*a_j,
 \qquad C_{ijk}(f)=-\pair{p_{ij}\sm f^*a_k}{[S^4]}.
\]
The binary periods are
$\lambda_{ij}(f)=\pair{Q(p_{ij})}{[S^4]}$, using the same
primitive equations over $\F$ and
$Q(p)=p\sm p+p\sm_1\delta p$.
Their normalization is explicit: the diagonal formulas need no
correction, and the mixed period $\lambda_{ij}$ is corrected by
$C_{iij}\bmod2$. A circle-bundle interpretation and the
Barratt--Hilton identity determine these corrections for every
marked two-dimensional target.

For the basic example $X=S^2\vee S^2$, let
$w=[\iota_1,\iota_2]$ and $\beta_i=[\iota_i,w]$.
Two integer periods $I_1,I_2$ have the identity matrix on
$\beta_1,\beta_2$. Three mod-two invariants
$\kappa_1,\kappa_2,\kappa_{12}$ vanish there and have the identity
matrix on
\[
 \iota_1\eta_2\eta_3,\qquad\iota_2\eta_2\eta_3,
 \qquad w\eta_3,\qquad\eta_3=\Sigma\eta_2.
\]
Consequently,
\begin{equation}\label{eq:intro-complete}
 (I_1,I_2,\kappa_1,\kappa_2,\kappa_{12}):
 \pi_4(S^2\vee S^2)\xrightarrow{\cong}\Z^2\oplus(\Z/2)^3.
\end{equation}
Two maps are homotopic exactly when their five values agree;
all five vanish exactly for a null-homotopic map.
Five binary primitive equations compute the three torsion
coordinates directly on the source, with
$\kappa_{12}=\lambda_{12}+I_1\bmod2$.
For three target spheres the corresponding complete data are
eight integers and six binary values.

\paragraph{Integral lattices and corrected formulas.}
Proposition~\ref{prop:period-lattice} determines the integral
bar-period lattice of a wedge of two-spheres in every degree,
answering the cokernel question of \cite[Problem~11]{Sinha} for
this family. For two spheres its first nontrivial index in the
integer dual of free homotopy is $64$, in degree $11$.
Proposition~\ref{prop:corrected-period} gives explicit third-order
corrections when target products vanish only in cohomology.

\paragraph{Hopf attachments.}
For $Y_n=S^2\cup_{n\eta}e^4$, $n\ge1$, we construct
$\tau_n:\pi_3(Y_n)\xrightarrow{\cong}\Z/n$ and, for even $n$,
$\kappa_n:\pi_4(Y_n)\xrightarrow{\cong}\Z/2$, each normalized
to one on the specified generator. For odd $n$, $\pi_4(Y_n)=0$.
In degree five, a mixed integral period $h_n$ is a primitive
coordinate on the free quotient, while the cubic period satisfies
$q_n=nh_n$ and has image $n\Z$
(Theorems~\ref{yn:thm:main} and \ref{modtwo:thm:main}).
Thus the marked cubic normalization records $n$, although these
spaces have the same rational homotopy type. The mod-two formula
currently requires a bundle lift or the associated map to a
Moore space, as specified in its theorem.

\paragraph{The evaluation algorithm.}
A supplied shelling gives integral primitive operators in all
intermediate degrees, extending \cite{MS} to
successive formulas. For fixed target and formula data, evaluation
takes linearly many arithmetic operations in the number of source
facets (Theorem~\ref{thm:algorithm}). Reduction of these operators
also handles finite coefficients. Constructing the required target
data and shelling, and bounding coefficient bit lengths, are
separate tasks.

\subsection{Relation to earlier work and organization}
Chen, Sullivan, Haefliger, and Hain provide the classical background
\cite{Chen,Sullivan,Haefliger,Hain}. Sinha--Walter construct
integral bar Hopf pairings and a complete rational description
through the Harrison complex \cite{SW}; see also Wierstra's
differential-form formulas \cite{Wierstra}.
Our contribution is the discrete realization, explicit integral
and finite-coefficient normalization, complete coordinates in the
stated cases, and the primitive evaluation operator.
The group decompositions are classical Hilton--Milnor consequences,
and the lattice result also uses Adams. The binary formulas realize
classical functional Steenrod operations \cite{MT,Steenrod}; their
normalized combination with the integer periods detects torsion,
which additive integer-valued periods necessarily annihilate.

The algorithms of \v{C}adek and collaborators
\cite{CadekGroups,CadekMaps} compute homotopy groups and mapping
classes under their dimension hypotheses. The constructive result
here evaluates a prescribed homotopy period on a supplied map,
using integral primitive operators in every intermediate degree.

Sections~\ref{sec:forms}--\ref{sec:proofs} give the general scheme
and common lemmas. Sections~\ref{sec:integral}--\ref{sec:wedge-modtwo}
prove the two-dimensional results, followed by the comparison with
Novikov in Section~\ref{sec:novikov}. Complements and Hopf
attachments occupy Sections~\ref{sec:extensions}--\ref{sec:hopf-attachments}.
The final section states remaining questions. The appendix proves
the construction and arithmetic bound for the primitive operators.

\section{The discrete construction and its main properties}
\label{sec:forms}

\subsection{Finite period data}
Let $L$ be a simply connected finite complex and let $m\ge3$.
Write $\PL(L)$ for compatible rational polynomial differential forms
on its simplices. Fix a rational commutative differential graded
algebra $A$ with $A^0=\Q$, $A^1=0$, and a morphism
$\rho:A\to\PL(L)$.

A finite primitive formula is specified by a triangular extension
\begin{equation}\label{eq:recipe-intro}
 E=A\otimes\Lambda(u_1,\ldots,u_s),\qquad
 \dd u_j=P_j\in A\otimes\Lambda(u_1,\ldots,u_{j-1}),
\end{equation}
where $\dd P_j=0$ and $1\le |u_j|\le m-2$, together with a cocycle
$z\in E^m$. The notation $\Lambda$ denotes the free graded
commutative algebra. Only finitely many elements of $A$ and their
realized forms occur in the formula. These data express the
compatibility conditions implicit in \eqref{eq:scheme}.

For a simplicial map $f:K\to L$, where $K$ is an oriented
triangulation of $S^m$, extend $f^*\rho$ to $\Phi_f:E\to\PL(K)$
by successively choosing
\begin{equation}\label{eq:abstract-primitives}
 \dd\Phi_f(u_j)=\Phi_f(P_j).
\end{equation}
The right-hand side is closed of degree between $2$ and $m-1$,
so it is exact. Define the period
\begin{equation}\label{eq:period}
 \Hcal_z(f)=\int_K\Phi_f(z).
\end{equation}
This formulation includes ordinary cohomology pairings when no
primitive is needed. The secondary and higher periods considered
below use one or more primitive steps. The classical formula
for $S^{2n-1}\to S^n$ fits with $m=2n-1$ and one primitive
of degree $n-1$, for every $n\ge2$.

\begin{lemma}[Independence of primitives]\label{lem:cylinder}
The number in \eqref{eq:period} is independent of the choices in
\eqref{eq:abstract-primitives}, depends only on $[z]\in H^m(E)$,
and is invariant under homotopy of $f$. It is unchanged by a
compatible CDGA homotopy of $\rho$ and by subdivision of $K$.
\end{lemma}

\subsection{Simplicial primitive equations}
For an ordered complex we use
\[
 (\delta c)[v_0,\ldots,v_{r+1}]
 =\sum_{i=0}^{r+1}(-1)^i
 c[v_0,\ldots,\widehat v_i,\ldots,v_{r+1}]
\]
and, on increasingly ordered vertices,
\begin{equation}\label{eq:cup}
 (c\sm d)[v_0,\ldots,v_{r+t}]
 =c[v_0,\ldots,v_r]d[v_r,\ldots,v_{r+t}],
 \quad |c|=r,\quad |d|=t.
\end{equation}
The cup product is associative and satisfies the Leibniz rule.
Strict naturality is used only for order-preserving simplicial maps.
Put $f_i=f_i(K)$ for the number of $i$-simplices.

\begin{lemma}[Solvability]\label{lem:linear}
Let $1\le r<m$ and $g\in Z^r(K;\Q)$. The equation
\begin{equation}\label{eq:linear}
 \delta b=g
\end{equation}
is a consistent finite linear system with $f_{r-1}$ variables and
$f_r$ equations. Each row has $r+1$ nonzero coefficients, all equal
to $\pm1$. If $g$ is integral, an integral solution exists.
The rational solution set is a coset of $Z^{r-1}(K;\Q)$.
\end{lemma}

\begin{theorem}[Freedom in the choice of a primitive]
\label{thm:choices-dimension}
The affine dimension of the solution space in \eqref{eq:linear} is
\begin{equation}\label{eq:dimension}
 d_{r-1}(K)=
 \begin{cases}
 1,&r=1,\\[2pt]
 \displaystyle\sum_{i=0}^{r-2}(-1)^{r-2-i}f_i+(-1)^{r-1},&2\le r<m.
 \end{cases}
\end{equation}
There is a set $S$ of $d_{r-1}(K)$ oriented $(r-1)$-simplices
such that prescribing $b|_S$ gives a unique rational solution.
Consequently, each stage of a successive primitive construction has
a fixed-dimensional affine space of choices once the preceding
stages are fixed.

More generally, for a finite complex $K$ over a field $\mathbb F$,
$\delta b=g$ is solvable precisely when $[g]=0$. Its solution
space then has dimension
\begin{equation}\label{eq:betti-dimensions}
 \dim Z^{r-1}(K;\mathbb F)
 =\sum_{j=0}^{r-2}(-1)^{r-2-j}f_j
  +\sum_{j=0}^{r-1}(-1)^{r-1-j}b_j,
\end{equation}
where $b_j$ are the Betti numbers; the first sum is empty for $r=1$.
Over $\Z$, solvability is equivalent to integral exactness.
\end{theorem}

The first dimensions are $d_0=1$, $d_1=f_0-1$, and
$d_2=f_1-f_0+1$. Lemma~\ref{lem:linear} and
Theorem~\ref{thm:choices-dimension} are the degree-independent forms
of \cite[Lemma~2 and Theorem~3]{MS}. A whole successive construction
need not be one linear system: its right-hand sides may depend
polynomially on previous choices. The statement describes its
successive affine fibers. Arbitrary rational coordinate
normalizations need not preserve integrality.

\subsection{The discrete Novikov--Whitehead formula}
Let $\mathsf I:\PL(K)\to C^*(K;\Q)$ be integration over simplices,
and let $W:C^*(K;\Q)\to\PL(K)$ be the Whitney map.
Choose the sign of Dupont's local operator $s_D$ so that
\begin{equation}\label{eq:dupont}
 \dd s_D+s_D\dd=\id-W\mathsf I.
\end{equation}
These maps are recalled in Section~\ref{subsec:comparison-proof}.
At stage $j$, after earlier stages have been completed, put
$G_j=\Phi_f(P_j)$ and perform the finite calculation
\begin{equation}\label{eq:discrete-stage}
 \delta b_j=\mathsf I G_j,\qquad
 \Phi_f(u_j)=Wb_j+s_DG_j.
\end{equation}
Only the first equation requires a choice. Finally, for
$[K]=\sum_\sigma\varepsilon_\sigma\sigma$, set
\begin{equation}\label{eq:discrete-period}
 \Hcal_z^{\mathrm{disc}}(f)
 =\pair{\mathsf I\Phi_f(z)}{[K]}
 =\sum_{\dim\sigma=m}\varepsilon_\sigma
                    \int_\sigma\Phi_f(z).
\end{equation}

\begin{proposition}[Discrete realization]\label{thm:main-general}
Equations \eqref{eq:discrete-stage}--\eqref{eq:discrete-period}
define an exact rational invariant, independent of the solutions
$b_j$, and
\[
 \Hcal_z^{\mathrm{disc}}(f)=\Hcal_z(f).
\]
It is invariant under homotopy and subdivision and defines a
homomorphism $\pi_m(|L|)\to\Q$. For a prescribed finite formula,
its evaluation uses finitely many simplicial coboundary equations,
local polynomial operations, and evaluations on simplices.
\end{proposition}

This proposition gives a discrete representative of the prescribed
period. Its definition and invariance require no shellability.
The common algebraic mechanism is the Dupont contraction; its use
to transfer a $C_\infty$ structure to simplicial cochains is developed
in \cite{ChengGetzler}. Here it supplies exact primitives without
transferring the product.

\subsection{Constructive evaluation}\label{subsec:algorithm}
\begin{theorem}[Primitive operators and evaluation]
\label{thm:algorithm}
Let $K$ be a shellable triangulation of $S^m$ with $N_K$ facets.
A supplied shelling and fixed local vertex choices determine linear
operators
\[
 h_r:Z^r(K;\Q)\longrightarrow C^{r-1}(K;\Q),\qquad
 \delta h_r(g)=g,\qquad 1\le r<m,
\]
which preserve integrality. For fixed $m$, applying any $h_r$ costs
$O(N_K)$ arithmetic operations and $O(N_K)$ storage, with indexed
incidence data supplied.

For fixed target realization and finite period data, successive use
of these operators in \eqref{eq:discrete-stage} computes
$\Hcal_z^{\mathrm{disc}}(f)$ exactly with the same asymptotic bounds.
For an integral cup-product formula, the primitive steps preserve
integer coefficients. Without a supplied shelling, the general
rational construction still uses finitely many consistent linear
systems and can be evaluated by Gaussian elimination.
\end{theorem}

The bound concerns prescribed period data and counts arithmetic
operations. Target models, a shelling and indexed incidence data
are inputs; their construction and coefficient bit lengths are
separate costs. Nonshellable triangulations of spheres exist in
dimensions at least three \cite{Lickorish}. Deciding shellability
for general pure complexes is NP-complete \cite{Goaoc}; this
statement does not specialize automatically to inputs promised to
be sphere triangulations. No polynomial bound for constructing a
shellable subdivision is established here.
Appendix~\ref{sec:shelling} proves the evaluation bound.

The same primitive operator serves three cochain settings:
\begin{center}
\small
\begin{tabular}{@{}>{\raggedright\arraybackslash}p{.22\textwidth}>{\raggedright\arraybackslash}p{.22\textwidth}>{\raggedright\arraybackslash}p{.46\textwidth}@{}}
\toprule
Model & Coefficients & Role of the construction\\
\midrule
Polynomial forms & $\Q$ &
Proposition~\ref{thm:main-general} and the Whitney--Dupont correction
realize any prescribed finite commutative formula.\\[3pt]
Ordinary simplicial cochains & $\Z$, or reduction modulo $n$ &
Strict target identities or specified correction cochains give the
explicit periods in Sections~\ref{sec:integral}--\ref{sec:hopf-attachments}.\\[3pt]
Simplicial cochains with cup-$i$ & $\F$ &
Section~\ref{sec:wedge-modtwo} computes directly from the source.
For $Y_n$, Theorem~\ref{modtwo:thm:main} additionally requires
a supplied bundle lift with correction data, or a map to the
Moore model.\\
\bottomrule
\end{tabular}
\end{center}
The integral and finite-coefficient formulas are established directly
in their indicated models. Their primitive stages use the algorithm
of Theorem~\ref{thm:algorithm}; the integral statements do not follow
from the rational realization alone.

\section{Proofs and common lemmas}\label{sec:proofs}

\subsection{A common invariance lemma}\label{subsec:additivity}
\begin{lemma}[Successive primitives on a cylinder]\label{lem:invariance-package}
Let $R$ be $\Z$, $\Q$, or a finite coefficient ring, and consider
ordered simplicial cochains; for $R=\Q$ one may instead use
polynomial forms. Fix a successive-primitive formula whose
equations have degrees $2\le r_j\le m-1$. Assume that its
operations are natural and local, that the target identities make
every right-hand side closed on every source, and that its final
degree-$m$ expression $\Omega$ is closed on every source.
Then $\pair{\Omega}{[S^m]}$ is independent of all primitive choices,
homotopy invariant, and compatible with subdivision. If the formula
vanishes on a constant map with zero primitives, the evaluation is
additive. An integral formula satisfying
$\delta\Omega=nF^*\beta$ instead gives the same conclusions
modulo $n$.
\end{lemma}
\begin{proof}
Existence at each stage follows from $H^{r_j}(S^m;R)=0$.
On $Y=S^m\times I$ prescribe arbitrary endpoint primitives.
After extending the earlier stages, extend the next endpoint
cochain arbitrarily to $\widetilde b$. The closed difference
$G-\delta\widetilde b$ is relative to the two ends. Its obstruction
group is
\[
 H^{r_j}(Y,S^m\times\partial I;R)
       \cong H^{r_j-1}(S^m;R)=0.
\]
A relative primitive therefore corrects $\widetilde b$.
For polynomial forms use their extension property on simplicial
pairs and the relative de Rham theorem \cite[\S7]{Sullivan}.
Induction extends every stage. Stokes' formula gives equal endpoint
values; a constant homotopy compares arbitrary choices.

For additivity represent two based maps on $(D^m,S^{m-1})$,
constant on boundary collars. Relative primitives exist because
$H^{r_j}(D^m,S^{m-1};R)=0$. They paste in the pinch representative,
and locality makes the evaluations add. Ordered pullback and
evaluation on a subdivided fundamental cycle give subdivision
compatibility. One compares different simplicial approximations
on a common triangulated cylinder.

For the last assertion reduce the whole formula to $R=\Z/n$.
Its final cochain is then closed. Equivalently, integral Stokes
gives an endpoint difference divisible by $n$.
\end{proof}

\begin{proof}[Proof of Lemma~\ref{lem:cylinder}]
Apply Lemma~\ref{lem:invariance-package} to the realized triangular
extension. A change of $z$ by a coboundary has zero evaluation.
A compatible CDGA homotopy of $\rho$ supplies the target data on
the cylinder, so the same argument proves the last assertion.
\end{proof}

\subsection{The solution spaces of the coboundary equations}
\begin{proof}[Proof of Lemma~\ref{lem:linear}]
Assign one variable $b(\tau)$ to every oriented $(r-1)$-simplex.
For each $r$-simplex $\sigma=[v_0,\ldots,v_r]$, the equation is
\[
 \sum_{i=0}^r(-1)^i
 b[v_0,\ldots,\widehat v_i,\ldots,v_r]=g(\sigma).
\]
Since $H^r(S^m;\Q)=0$, a solution exists. If $g$ is integral,
$H^r(S^m;\Z)=0$ gives an integral solution. Two rational solutions
differ by an element of $Z^{r-1}(K;\Q)$, and adding any such cocycle
to a solution gives another solution.
\end{proof}

\begin{proof}[Proof of Theorem~\ref{thm:choices-dimension}]
Write $d_k=\dim Z^k(K;\Q)$. Connectedness gives $d_0=1$.
For $1\le k<m$, the vanishing of $H^k(S^m;\Q)$ gives
\[
 d_k=\dim\operatorname{im}(\delta:C^{k-1}\to C^k)
     =f_{k-1}-d_{k-1}.
\]
Iteration proves \eqref{eq:dimension}. Choose $d_{r-1}$ coordinate
functionals on $C^{r-1}(K;\Q)$ whose restrictions form a basis of
the dual of $Z^{r-1}(K;\Q)$. They correspond to a set $S$ of
oriented simplices, and restriction induces an isomorphism
$Z^{r-1}(K;\Q)\to\Q^S$. If $b_0$ is one solution, a prescribed
value of $b|_S$ determines a unique cocycle $c$ with
$c|_S=b|_S-b_0|_S$. Then $b=b_0+c$ is the required unique solution.
Apply the same argument at each stage after fixing the previous
ones. On a general complex the recursion becomes
$d_0=b_0$ and $d_k=f_{k-1}-d_{k-1}+b_k$; its iteration gives
\eqref{eq:betti-dimensions}. Rational exactness alone need not
imply integral exactness in the presence of torsion.
\end{proof}

In particular, choosing the coordinate values to be zero gives a
linear right inverse
\[
 h_r:Z^r(K;\Q)\longrightarrow C^{r-1}(K;\Q),
 \qquad \delta h_r(g)=g.
\]
Different such operators make different choices of primitives and
give the same period.

\subsection{Comparison with polynomial forms}
\label{subsec:comparison-proof}
The integration and Whitney maps are cochain maps and satisfy
$\mathsf I W=\id$. The Whitney form associated with an oriented
$r$-face $[i_0,\ldots,i_r]$ is
\[
 r!\sum_{k=0}^r(-1)^k t_{i_k}
  \dd t_{i_0}\wedge\cdots\wedge\widehat{\dd t_{i_k}}
  \wedge\cdots\wedge\dd t_{i_r}
\]
on every simplex containing that face. Dupont's operator $s_D$ is
compatible with face restrictions and satisfies \eqref{eq:dupont};
see \cite{Dupont,Lunardon}. Our sign is the negative of the homotopy
operator in the convention $\dd h+h\dd=W\mathsf I-\id$.

For a closed $r$-form $\alpha$, $1\le r<m$, define
\begin{equation}\label{eq:P}
 \Pcal_r\alpha=W h_r(\mathsf I\alpha)+s_D\alpha.
\end{equation}
Then
\[
 \dd\Pcal_r\alpha
 =W\delta h_r(\mathsf I\alpha)+\dd s_D\alpha
 =W\mathsf I\alpha+\alpha-W\mathsf I\alpha=\alpha.
\]
The same identity holds with any solution $b$ of
$\delta b=\mathsf I\alpha$ in place of $h_r(\mathsf I\alpha)$.

\begin{proof}[Proof of Proposition~\ref{thm:main-general}]
Inductively, $G_j=\Phi_f(P_j)$ is closed. Lemma~\ref{lem:linear}
provides $b_j$, and the preceding identity shows that
$\dd(Wb_j+s_DG_j)=G_j$. Thus the discrete procedure constructs a
valid map $\Phi_f$ satisfying \eqref{eq:abstract-primitives}.
Equation \eqref{eq:discrete-period} is exactly its period integral.
Independence and homotopy invariance follow from
Lemma~\ref{lem:cylinder}.

Additivity follows from Lemma~\ref{lem:invariance-package}.

Every operation is finite and rational. Pullbacks are affine
substitutions on simplices; $W$ and $s_D$ are local polynomial
operations. On an oriented standard simplex, monomial integration
is given by
\begin{equation}\label{eq:monomial}
 \int_{\Delta^r}t_0^{e_0}\cdots t_r^{e_r}\,
   \dd t_1\cdots\dd t_r
 =\frac{e_0!\cdots e_r!}{(r+e_0+\cdots+e_r)!}.
\end{equation}
This proves exactness and the final assertion.
\end{proof}

The correction $s_D\alpha$ in \eqref{eq:P} is essential to this
argument. Whitney interpolation is a cochain map but is not
multiplicative. Products in the general construction are taken in
the strictly graded commutative algebra $\PL(K)$.

\subsection{Representative changes for degree-four word periods}
\label{subsec:representatives}
\begin{lemma}[Target representatives]\label{lem:word-representatives}
Let $L$ be a two-dimensional complex, let $a_1,a_2,a_3$ be integral
$2$-cocycles, and let $f:K\to L$ be a simplicial map from a
triangulated $S^4$ with compatible vertex orders. Set $A_i=f^*a_i$.
The equations
\[
\delta u=A_1,\qquad \delta p=u\sm A_2
\]
have integral solutions. The integer $\pair{p\sm A_3}{[K]}$ is
independent of these solutions and of the representatives of the
three fixed target cohomology classes. The three classes may coincide.
\end{lemma}
\begin{proof}
All products of target cochains of total degree greater than two
vanish. Thus $\delta(u\sm A_2)=A_1\sm A_2=0$, and existence
follows from $H^2(S^4;\Z)=H^3(S^4;\Z)=0$.
Since
$\delta(p\sm A_3)=u\sm A_2\sm A_3=0$ on every source,
Lemma~\ref{lem:invariance-package} proves independence of primitives.

For representative changes, write $C=f^*c$ with $c\in C^1(L;\Z)$.
Replacing $a_1$ by $a_1+\delta c$ permits $u'=u+C$ and $p'=p$,
since $C\sm A_2=0$. Replacing $a_2$ instead permits
$p'=p-u\sm C$, since $A_1\sm C=0$; the change in the final
cochain is zero because $C\sm A_3=0$. Finally, replacing $a_3$
changes the evaluation by
\[
\pair{p\sm\delta C}{[K]}
=-\pair{\delta p\sm C}{[K]}
=-\pair{u\sm A_2\sm C}{[K]}=0.
\]
Changing occurrences separately handles coincident classes as well.
\end{proof}

\subsection{A cochain functional square}\label{subsec:functional-square}
All cochains in this subsection have coefficients in $\F$.
We use the natural ordered cup-$i$ products \cite{MM}, with
\begin{equation}\label{modtwo:eq:cupi}
 \delta(x\sm_i y)=\delta x\sm_i y+x\sm_i\delta y
                    +x\sm_{i-1}y+y\sm_{i-1}x,
 \qquad \sm_{-1}=0.
\end{equation}
For a two-cochain $v$, put $Q(v)=v\sm v+v\sm_1\delta v$.

\begin{lemma}[The four cochain identities]\label{lem:Q-identities}
Write $T=\delta v$. For any two-cochains $v,V,X$ and closed
three-cochain $t$, the following identities hold:
\begin{align}
 \delta Q(v)&=T\sm_1T,\label{modtwo:eq:Qd}\\
 T\sm_2T&=\delta(v\sm_1v+v\sm_2T),\label{eq:Q-extra}\\
 (t+\delta V)\sm_1(t+\delta V)
 &=t\sm_1t+\delta\bigl(Q(V)+t\sm_2\delta V\bigr),
                                                    \label{eq:Q-cone}\\
 Q(v+X)+Q(v)
 &=\delta(v\sm_1X+T\sm_2X)+Q(X)+T\sm_2\delta X.
                                                    \label{eq:Q-change}
\end{align}
On an ordered four-simplex one has
\begin{equation}\label{modtwo:eq:local}
 Q(v)[01234]=v[012]v[234]+v[034]T[0123]+v[014]T[1234].
\end{equation}
\end{lemma}
\begin{proof}
Expand each expression and apply \eqref{modtwo:eq:cupi}.
In the first identity the two copies of $v\sm\delta v$ and
$\delta v\sm v$ cancel. In the second, the terms
$v\sm_1T$ and $T\sm_1v$ cancel between the two differentials.
The cross terms in the third are $t\sm_1\delta V$ and
$\delta V\sm_1t=\delta(t\sm_2\delta V)+t\sm_1\delta V$.
For the fourth, expand $Q(v+X)$ and use
\eqref{modtwo:eq:cupi} with $(v,X,1)$ and $(T,X,2)$.
The local formula is the Alexander--Whitney product and the two
terms in the cup-one product of degrees two and three.
\end{proof}

\begin{lemma}[Functional square and its normalization]
\label{lem:functional-square}
Let $g:S^4\to Z$ satisfy $g_*[S^4]=0$ in $H_4(Z;\Z)$.
Choose $\xi\in Z^3(Z;\F)$ and $R\in C^4(Z;\F)$ with
$\delta R=\xi\sm_1\xi$. For $\delta v=g^*\xi$, set
\begin{equation}\label{eq:functional-square}
 \mathfrak s_\xi(g)=\pair{Q(v)+g^*R}{[S^4]}.
\end{equation}
This is the functional $\Sq^2_g[\xi]$, with zero indeterminacy.
It is independent of $v$, of $R$, and of the representative $\xi$
with its corresponding correction, and is natural under target
maps. It is additive on classes satisfying the stated homology
condition. Moreover:
\begin{enumerate}[label=(\roman*)]
\item for the normalized $\theta\in H^3(S^3;\F)$,
$\mathfrak s_\theta(\eta_3)=1$;
\item $\mathfrak s_\xi([a,b])=0$ for $a:S^2\to Z$ and
$b:S^3\to Z$ whenever $\Sq^2[\xi]=0$.
\end{enumerate}
\end{lemma}
\begin{proof}
The homology assumption implies $g^*H^4(Z;\F)=0$: reduce the
integral equality $g_*[S^4]=0$ modulo two and pair. Thus the
usual indeterminacy
$\Sq^2H^2(S^4;\F)+g^*H^4(Z;\F)$ is zero
\cite[Chapter~16, pp.~156--160]{MT}.

Here is a direct cochain identification. In the mapping cylinder
of $g$, with retraction $\rho$ to $Z$, put $t=\rho^*\xi$ and
extend $v$ to $V$. The relative cocycle $\alpha=t+\delta V$
represents the unique extension of $[\xi]$ to the mapping cone.
By \eqref{eq:Q-cone},
\[
 \alpha\sm_1\alpha
 =\delta\bigl(Q(V)+t\sm_2\delta V+\rho^*R\bigr).
\]
On the source the bracket restricts to
$Q(v)+g^*R+g^*\xi\sm_2g^*\xi$. The last term is exact by
\eqref{eq:Q-extra}. The connecting homomorphism identifies
\eqref{eq:functional-square} with the coefficient of the top cone
class in $\Sq^2[\alpha]$.

Primitive independence, homotopy invariance, and additivity also
follow directly from Lemma~\ref{lem:invariance-package}, since
$\delta(Q(v)+g^*R)=0$ on every source. Changing $R$ by a cocycle
has zero evaluation by the homology assumption. If
$\xi' =\xi+\delta x$, use
\[
 R'=R+Q(x)+\xi\sm_2\delta x,\qquad v'=v+g^*x.
\]
Equations \eqref{eq:Q-cone} and \eqref{eq:Q-change} prove both
the required differential and equality of the evaluations.
Pullback of these data proves naturality.

For (i), $C_{\eta_3}\simeq\Sigma\mathbb CP^2$ and
$\Sq^2(\Sigma x)=\Sigma(x^2)\ne0$ for the degree-two generator
$x$ of $\mathbb CP^2$ \cite[\S4.L]{Hatcher}.
For (ii), the map $a\vee b:S^2\vee S^3\to Z$ extends to a
map of cones $S^2\times S^3\to C_{[a,b]}$, equal to the identity
on the attached five-cell. It pulls $[\alpha]$ back to a multiple
of the degree-three class from $S^3$, whose $\Sq^2$ is zero.
The top cone class pulls back to the nonzero product class.
Naturality proves that its coefficient is zero. The homology
condition for $[a,b]$ holds since it factors through $S^2\vee S^3$.
\end{proof}

\section{Two-dimensional targets: integral periods}\label{sec:integral}
\label{subsec:many-spheres}

Let $L$ be a simply connected finite two-dimensional simplicial
complex, and put $r=\operatorname{rank}H_2(L;\Z)$. Choose integral
cocycles $a_1,\ldots,a_r$ representing a basis of $H^2(L;\Z)$.
Fix a target vertex order. For a simplicial $f:K\to L$, $|K|=S^4$,
order source vertices by their images, resolving ties arbitrarily.
Then pullback preserves the Alexander--Whitney product strictly.
Set $A_i=f^*a_i$. The target dimension gives
\begin{equation}\label{eq:strict-zero}
 A_i\sm A_j=0\qquad\hbox{for every }i,j.
\end{equation}
Choose integral primitives and define
\begin{equation}\label{eq:many-primitives}
 \delta u_i=A_i,\qquad \delta p_{ij}=u_i\sm A_j,\qquad
 C_{ijk}(f)=-\pair{p_{ij}\sm A_k}{[K]}.
\end{equation}

\begin{theorem}[Integral coordinates in degree four]
\label{thm:many-spheres}
These periods are integer-valued homomorphisms on $\pi_4(L)$,
independent of primitives and representatives of the marked classes.
The selected family
\begin{equation}\label{eq:selected-words}
 \{C_{iij},C_{jji}:i<j\}\ \cup\
 \{C_{ijk},C_{jik}:i<j<k\}
\end{equation}
induces an isomorphism
$\pi_4(L)/\Tor\pi_4(L)\to\Z^{(r^3-r)/3}$.
Its matrix on the Whitehead products specified in the proof is
the identity. Moreover,
\begin{equation}\label{eq:many-pi4}
 \pi_4(L)\cong\Z^{(r^3-r)/3}\oplus(\Z/2)^{r(r+1)/2}.
\end{equation}
For $r\le1$, the selected family and the free quotient are zero.
\end{theorem}

\subsection{Orientation and the bar comparison}\label{sec:normalization}
For $\alpha:S^p\to L$ and $\beta:S^q\to L$, use the map
\[
 \partial(D^p\times D^q)\longrightarrow S^p\vee S^q
              \xrightarrow{\alpha\vee\beta}L
\]
to define $[\alpha,\beta]$. The product has its $D^p$ factor first
and outward-normal-first boundary orientation. Its two boundary
pieces map to the corresponding quotient spheres, with the disk
orientations. With the last coordinate as loop time, adjunction
obeys
\begin{equation}\label{eq:adjunction-sign}
 \nu[\alpha,\beta]=(-1)^{p-1}
                   \langle\nu\alpha,\nu\beta\rangle;
\end{equation}
see \cite[\S10]{Rezk} and \cite{GWWhitehead}.

The subalgebra $\Z\cdot1\oplus\bigoplus_i\Z a_i$ is a
cohomology model of $L$, with zero differential and zero products
of positive-degree elements. Thus each $a_i|a_j|a_k$ is a
degree-three bar cocycle. Put
\begin{equation}\label{eq:word-J}
 J_{ijk}(f)=\pair{p_{ij}\sm A_k}{[K]}=-C_{ijk}(f).
\end{equation}
Our bar differential signs are
\begin{align}
 d_B(u_i|A_j|A_k)&=A_i|A_j|A_k+(u_i\sm A_j)|A_k,
                                                    \label{eq:bar1}\\
 d_B(p_{ij}|A_k)&=(u_i\sm A_j)|A_k-p_{ij}\sm A_k.
                                                    \label{eq:bar2}
\end{align}
Weight reduction therefore gives
\begin{equation}\label{eq:bar-evaluation}
 \pair{a_i|a_j|a_k}{[f]}_{\mathrm{Hopf}}
      =-J_{ijk}(f)=C_{ijk}(f).
\end{equation}
The integral bar--loop comparison identifies this pairing with
evaluation on the loop adjoint \cite{AdamsCobar,SW}.

To make its sign unambiguous, write
$\mathcal T(f)=h(\nu f)\in H_3(\Omega\bigvee_rS^2;\Z)$.
By Bott--Samelson and James \cite{BottSamelson,James}, loop homology
is $T(x_1,\ldots,x_r)$ with $|x_i|=1$, and the Samelson product
maps to the graded commutator. We use ordinary tensor coefficients:
the graded evaluation of three degree-one dual letters on a tensor
word has sign $(-1)^3=-1$. With this sign and
\eqref{eq:bar1}--\eqref{eq:adjunction-sign}, $C_{ijk}$ is the
ordinary coefficient of $x_ix_jx_k$ in $\mathcal T(f)$.
The raw cochain period $J_{ijk}$ has the opposite sign.
The coefficient calculation below applies uniformly to repeated
and distinct labels.

\subsection{Proof of the integral-coordinate theorem}
\begin{proof}[Proof of Theorem~\ref{thm:many-spheres}]
Lemma~\ref{lem:word-representatives} gives integral existence and
representative independence. The identity
$\delta(p_{ij}\sm A_k)=u_i\sm A_j\sm A_k=0$ holds on every
source. Lemma~\ref{lem:invariance-package} proves invariance and
additivity. The bar comparison fixes their normalization.

Choose $\alpha_i:S^2\to L$ dual to $[a_i]$ under Hurewicz.
The wedge map $\bigvee_i\alpha_i:\bigvee_rS^2\to L$ is a
homology equivalence of simply connected CW-complexes, hence a
homotopy equivalence. On this wedge, \eqref{eq:adjunction-sign}
gives
\begin{equation}\label{eq:general-triple-tensor}
 \mathcal T([\alpha_i,[\alpha_j,\alpha_k]])
 =x_ix_jx_k+x_ix_kx_j-x_jx_kx_i-x_kx_jx_i.
\end{equation}
For $i<j$, select
\[
 [\alpha_i,[\alpha_i,\alpha_j]],\qquad
 [\alpha_j,[\alpha_i,\alpha_j]].
\]
Their images are $x_i^2x_j-x_jx_i^2$ and
$x_j^2x_i-x_ix_j^2$, giving the identity matrix for
$C_{iij},C_{jji}$. For $i<j<k$, select
\[
 U=[\alpha_i,[\alpha_j,\alpha_k]],\qquad
 V=[\alpha_j,[\alpha_i,\alpha_k]].
\]
Their six coefficients are
\begin{equation}\label{eq:distinct-block}
\begin{array}{c|rrrrrr}
 &ijk&ikj&jik&jki&kij&kji\\\hline
 \mathcal T(U)&1&1&0&-1&0&-1\\
 \mathcal T(V)&0&-1&1&1&-1&0
\end{array},
\end{equation}
so $C_{ijk},C_{jik}$ also give an identity block. Distinct
multidegrees do not interact. The number of selected periods is
$2\binom r2+2\binom r3=(r^3-r)/3$.

Hilton--Milnor \cite{Hilton,Milnor} gives this free rank from
weight-three products. The weight-one and weight-two summands
are $r$ copies of $\pi_4(S^2)=\Z/2$ and $\binom r2$ copies of
$\pi_4(S^3)=\Z/2$, respectively. This proves
\eqref{eq:many-pi4}. The identity matrix gives a split surjection
to a free group of the same rank, whose kernel is exactly torsion.
\end{proof}

\subsection{The wedge of two spheres}\label{subsec:wedge-example}
\begin{example}\label{thm:main-wedge}
Take $X=S^2_a\vee S^2_b$, with oriented inclusions $\iota_1,\iota_2$
and normalized cocycles $a,b$. Write $A=f^*a$, $B=f^*b$, and choose
\begin{equation}\label{eq:four-primitives-intro}
 \delta u=A,\quad \delta v=B,\quad
 \delta p=u\sm A,\quad\delta q=v\sm B.
\end{equation}
Then the two integral coordinates are
\begin{equation}\label{eq:J}
 J_1=\pair{p\sm B}{[K]},\quad J_2=\pair{q\sm A}{[K]},\qquad
 I_1=-J_1=C_{112},\quad I_2=-J_2=C_{221}.
\end{equation}
Put $w=[\iota_1,\iota_2]$ and $\beta_i=[\iota_i,w]$. Then
\begin{equation}\label{eq:Hilton}
 \pi_4(X)=\Z\beta_1\oplus\Z\beta_2\oplus(\Z/2)^3,
 \qquad\ker(I_1,I_2)=\Tor\pi_4(X),
\end{equation}
and
\begin{equation}\label{eq:identity}
 (I_i(\beta_j))_{i,j=1,2}=\begin{pmatrix}1&0\\0&1\end{pmatrix}.
\end{equation}
Indeed, for $x=x_1$, $y=x_2$ the tensor images are
\begin{align}
 \mathcal T(w)&=-(xy+yx),\label{eq:Tw}\\
 \mathcal T(\beta_1)&=x^2y-yx^2,\label{eq:Tbeta1}\\
 \mathcal T(\beta_2)&=y^2x-xy^2.\label{eq:Tbeta2}
\end{align}
There is no factor of $1/2$. For fixed $A,B$, the four equations
are jointly linear, and their rational solution space has dimension
\begin{equation}\label{eq:wedge-dimension}
 2d_1+2d_2=2(f_0-1)+2(f_1-f_0+1)=2f_1(K).
\end{equation}
Every first-stage choice lifts to the second stage by strict
target vanishing, so Theorem~\ref{thm:choices-dimension} applies.
\end{example}

For comparison, $\mathcal T([\iota_1,\iota_1])=-2x^2$ gives
$\mathcal T([[\iota_1,\iota_1],\iota_2])=-2(x^2y-yx^2)$.
Table~\ref{tab:normalization} records the resulting free coordinates.
The three torsion coordinates follow in the next section.
\begin{table}[ht]
\centering
\begin{tabular}{@{}lrrrr@{}}
\toprule
Class & $J_1$ & $J_2$ & $I_1$ & $I_2$\\
\midrule
$[\iota_1,[\iota_1,\iota_2]]$ & $-1$ & $0$ & $1$ & $0$\\
$[\iota_2,[\iota_1,\iota_2]]$ & $0$ & $-1$ & $0$ & $1$\\
$[[\iota_1,\iota_1],\iota_2]$ & $2$ & $0$ & $-2$ & $0$\\
$[[\iota_2,\iota_2],\iota_1]$ & $0$ & $2$ & $0$ & $-2$\\
$[\iota_i,[\iota_i,\iota_i]]$ & $0$ & $0$ & $0$ & $0$\\
Any torsion class & $0$ & $0$ & $0$ & $0$\\
\bottomrule
\end{tabular}
\caption{Normalization with the ordered-product boundary orientation.}
\label{tab:normalization}
\end{table}

\section{Two-dimensional targets: complete mod-two coordinates}
\label{sec:wedge-modtwo}

Retain the marked two-dimensional target $L$, its cocycles $a_i$,
and the maps $\alpha_i:S^2\to L$ of Theorem~\ref{thm:many-spheres}.
All cochains in this section are over $\F$, unless specified otherwise.
For $f:K\to L$, $|K|=S^4$, put $A_i=f^*a_i$ and solve
\begin{equation}\label{wedge:eq:raw}
 \delta u_i=A_i,\qquad \delta p_{ij}=u_i\sm A_j,\qquad
 \lambda_{ij}(f)=\pair{Q(p_{ij})}{[K]}.
\end{equation}
Here $Q$ is the operation in Lemma~\ref{lem:Q-identities}.
Write $\overline C$ for the reduction modulo two of an integral
period $C$. The following theorem gives the normalization in terms of the
integral word periods.

\begin{theorem}[Complete fourth-homotopy coordinates]
\label{wedge:thm:main}\label{wedge:cor:general}
For $1\le i\le r$ and $i<j$, put
\begin{equation}\label{wedge:eq:general-calibration}
 \kappa_{ii}=\lambda_{ii},\qquad
 \kappa_{ij}=\lambda_{ij}+\overline C_{iij}
            =\lambda_{ji}+\overline C_{jji}.
\end{equation}
These are well-defined homomorphisms, independent of primitives,
target cocycle representatives, compatible vertex orders, and
simplicial models preserving the marked cohomology basis.
Together with the selected integral periods $C_s$ in
\eqref{eq:selected-words}, they give an isomorphism
\begin{equation}\label{wedge:eq:complete}
 (C_s,\kappa_{ij}):\pi_4(L)\xrightarrow{\cong}
 \Z^{(r^3-r)/3}\oplus(\Z/2)^{r(r+1)/2}.
\end{equation}
Every $\kappa_{ij}$ vanishes on the free basis of
Theorem~\ref{thm:many-spheres}. On the torsion basis
\[
 t_i=\alpha_i\eta_2\eta_3,\qquad
 t_{ij}=[\alpha_i,\alpha_j]\eta_3\quad(i<j),
\]
their matrix is the identity, with diagonal indices corresponding
to $t_i$ and unordered pairs to $t_{ij}$.
\end{theorem}

\subsection{Strict vanishing and the intrinsic functional square}
\begin{lemma}[Strict dimensional vanishing]\label{wedge:lem:dimension}
Let $F:Z\to L$ be an ordered simplicial map with $\dim L\le2$.
For any one-cochain $u$ on $Z$ and two-cochain $b$ on $L$,
$T=u\sm F^*b$ satisfies $T\sm_1T=0$ on every source $Z$.
\end{lemma}
\begin{proof}
On $[012345]$, the three terms are
\[
 T[0125]T[2345]+T[0145]T[1234]+T[0345]T[0123].
\]
For $B=F^*b$, their pairs of two-face factors are
\[
 (B[125],B[345]),\qquad (B[145],B[234]),\qquad (B[345],B[123]).
\]
Nonzero pullback on a two-face requires three distinct image
vertices. In each pair, weak monotonicity then requires at least
four distinct image vertices. The whole simplex maps into a simplex
of $L$ with at most three vertices. Every term vanishes separately.
\end{proof}

The two primitive equations in \eqref{wedge:eq:raw} have degrees
two and three. Their right-hand sides are closed because
$A_i\sm A_j=0$. Lemmas~\ref{lem:Q-identities} and
\ref{wedge:lem:dimension} give $\delta Q(p_{ij})=0$ on every source,
including homotopy cylinders. Lemma~\ref{lem:invariance-package}
therefore proves primitive independence, homotopy invariance,
subdivision compatibility, and additivity of $\lambda_{ij}$.
The next lemma identifies what these homomorphisms measure.

\begin{lemma}[Circle-bundle interpretation]\label{lem:circle-raw}
Let $p_i:E_i\to L$ be the principal circle bundle with first Chern
class $[a_i]$. There is a canonical class
$\zeta_{ij}\in H^3(E_i;\Z)$ characterized by
$p_{i!}\zeta_{ij}=[a_j]$. Every $f:S^4\to L$ has a lift
$\widetilde f:S^4\to E_i$, unique up to homotopy, and
\begin{equation}\label{eq:raw-intrinsic}
 \lambda_{ij}(f)=\mathfrak s_{\overline\zeta_{ij}}(\widetilde f).
\end{equation}
In particular, the raw invariant itself depends only on the
marked classes $[a_i],[a_j]$.
\end{lemma}
\begin{proof}
Since $[a_i]$ is primitive, the homotopy sequence gives
$\pi_1(E_i)=0$, identifies $\pi_2(E_i)$ with the kernel of
$\pi_2(L)\xrightarrow{[a_i]}\Z$, and makes
$p_{i*}:\pi_k(E_i)\to\pi_k(L)$ an isomorphism for $k\ge3$.
The obstruction and ambiguity for a lift of $f$ are respectively
$H^2(S^4;\Z)$ and $H^1(S^4;\Z)$, both zero.

Building the bundle over the cells of $L$ gives a finite
three-dimensional CW model for $E_i$. Replace it by a finite
three-dimensional simplicial model and approximate the projection
simplicially, with compatible vertex orders. Since both sides of
\eqref{eq:raw-intrinsic} are homotopy invariant, we may represent
$f$ by the composite of its lift and this projection.
The Gysin sequence gives $p_i^*[a_i]=0$, so choose an integral
one-cochain $w_i$ with $\delta w_i=p_i^*a_i$.
The normalized transgression identifies its restriction to the
positive fiber with the generator of $H^1(S^1;\Z)$.
Thus
\[
 \xi_{ij}=w_i\sm p_i^*a_j
\]
is a three-cocycle, since $\delta\xi_{ij}=p_i^*(a_i\sm a_j)=0$.
The Gysin sequence gives an isomorphism
$p_{i!}:H^3(E_i;\Z)\to H^2(L;\Z)$.
In the two-row Serre spectral sequence, the leading term of
$\xi_{ij}$ is $[a_j]$ times the positive fiber generator. Hence
$p_{i!}[\xi_{ij}]=[a_j]$, which identifies its class canonically.

Reduce these cochains modulo two. Since $\dim E_i=3$, one has
$\xi_{ij}\sm_1\xi_{ij}=0$ and $H_4(E_i;\Z)=0$.
For the admissible first primitive $u_i=\widetilde f^*w_i$, the
second right-hand side in \eqref{wedge:eq:raw} is
$\widetilde f^*\xi_{ij}$. Lemma~\ref{lem:functional-square}, with
$R=0$, proves \eqref{eq:raw-intrinsic}. Primitive independence
extends the equality to all choices in \eqref{wedge:eq:raw}.
The intrinsic characterization by fiber integration and naturality
of the functional square prove the final assertion.
\end{proof}

\subsection{Values on torsion and on the free generators}
For $\gamma:S^3\to L$ define the integral binary Hopf period
\[
 H_{ij}(\gamma)=\pair{u_i\sm\gamma^*a_j}{[S^3]},
 \qquad \delta u_i=\gamma^*a_i.
\]
\begin{lemma}[Composition with the suspended Hopf map]
\label{wedge:lem:composition}
One has
\begin{equation}\label{wedge:eq:composition}
 \lambda_{ij}(\gamma\eta_3)=H_{ij}(\gamma)\pmod2.
\end{equation}
\end{lemma}
\begin{proof}
The cocycle $T=u_i\sm\gamma^*a_j$ on $S^3$ represents
$H_{ij}(\gamma)$ times its normalized degree-three class.
Pullback of $u_i$ along $\eta_3$ is an admissible first primitive
for the composite. The second equation is $\delta p=\eta_3^*T$.
Lemma~\ref{lem:functional-square}, with target $S^3$ and $R=0$,
identifies $\pair{Q(p)}{[S^4]}$ with the functional square of
$\eta_3$ on $[T]$. Its unit normalization proves the formula.
\end{proof}

On $\alpha_k\eta_2$, the binary period $H_{ij}$ is one precisely
when $i=j=k$, and is zero otherwise. On
$[\alpha_k,\alpha_l]$, $k<l$, its value modulo two is one
precisely when $(i,j)=(k,l)$ or $(l,k)$. The first assertion is
the Hopf invariant one normalization. For the second, the universal
mapping cone is $S^2\times S^2$: the mixed cup pairing is one,
and both squares are zero. Equation~\eqref{wedge:eq:composition}
therefore gives the identity matrix on the stated torsion basis.

The free-part values follow from the Barratt--Hilton identity.
Its mod-two consequence is
\begin{equation}\label{eq:BH-modtwo}
 [a,b\eta_2]\equiv [a,b]\eta_3+[[a,b],b]
                  \pmod{2\pi_4(L)},\qquad a,b\in\pi_2(L).
\end{equation}
See \cite[Theorem~3.24]{BarrattHilton} and
\cite[Corollary~2.17]{PTV}. In the distributivity formula the
linear term is $[a,b]\eta_3$; the only higher term has coefficient
the suspended second James--Hopf invariant of $\eta_2$, of degree
$\pm1$. Higher terms vanish by dimension. Reduction modulo two
removes the orientation signs, giving \eqref{eq:BH-modtwo}.

\begin{lemma}[Free-part values]\label{lem:raw-free-values}
On the free basis of Theorem~\ref{thm:many-spheres}, $\lambda_{ii}$
is zero. For $i\ne j$, $\lambda_{ij}$ agrees there with
$\overline C_{iij}$.
\end{lemma}
\begin{proof}
Fix $i$. If $k\ne i$, the map $\alpha_k$ lifts to $E_i$; every
$\gamma:S^3\to L$ also lifts. The Whitehead product of these
lifts represents the lift of $[\alpha_k,\gamma]$.
Lemmas~\ref{lem:circle-raw} and \ref{lem:functional-square}(ii)
therefore give
\begin{equation}\label{eq:outer-lift-zero}
 \lambda_{ij}([\alpha_k,\gamma])=0\qquad(k\ne i).
\end{equation}
For $k\ne i$, apply \eqref{eq:BH-modtwo} with
$a=\alpha_k$, $b=\alpha_i$. The left side has value zero by
\eqref{eq:outer-lift-zero}. The iterated-product term differs
from $[\alpha_i,[\alpha_i,\alpha_k]]$ only by a sign, and
\eqref{wedge:eq:composition} gives
\[
 \lambda_{ij}([\alpha_i,[\alpha_i,\alpha_k]])
   =H_{ij}([\alpha_i,\alpha_k])\bmod2
   =\begin{cases}1,&j=k,\\0,&j\ne k.\end{cases}
\]
This includes zero when $j=i$. If a triple has three distinct
indices and outer index $i$, the Jacobi identity expresses it,
up to signs, as the sum of two triples whose outer indices differ
from $i$. Both values vanish by \eqref{eq:outer-lift-zero}.
All other free generators already have outer index different from
$i$. Comparison with the coefficient matrix in
Theorem~\ref{thm:many-spheres} proves the claim.
\end{proof}

\begin{proof}[Proof of Theorem~\ref{wedge:thm:main}]
The raw maps are homomorphisms by Lemma~\ref{lem:invariance-package},
and they are intrinsic by Lemma~\ref{lem:circle-raw}.
Lemma~\ref{lem:raw-free-values} proves that the correction in
\eqref{wedge:eq:general-calibration} kills every free generator.
Integral periods vanish on torsion, so the correction preserves
the identity torsion matrix established above. Together with the
identity free matrix of Theorem~\ref{thm:many-spheres}, this proves
\eqref{wedge:eq:complete}. Comparing on this entire basis also
proves the equality of the two mixed formulas in
\eqref{wedge:eq:general-calibration}. The case $r=0$ is empty;
for $r=1$ only the diagonal invariant remains.
\end{proof}

\subsection{The wedge of two spheres and direct computation}
For the wedge example in Section~\ref{subsec:wedge-example}, write
$A=A_1$, $B=A_2$, $u=u_1$, $v=u_2$. Five binary equations suffice:
\begin{equation}\label{wedge:eq:primitives}
 \delta u=A,\quad\delta v=B,\quad
 \delta p_{11}=u\sm A,\quad\delta p_{22}=v\sm B,\quad
 \delta p_{12}=u\sm B.
\end{equation}
The three normalized formulas are
\begin{align}
 \kappa_1(f)&=\pair{Q(p_{11})}{[K]},\label{wedge:eq:k1}\\
 \kappa_2(f)&=\pair{Q(p_{22})}{[K]},\label{wedge:eq:k2}\\
 \kappa_{12}(f)&=\pair{Q(p_{12})+p_{11}\sm B}{[K]}.
                                                    \label{wedge:eq:k12}
\end{align}
They hold for every compatible ordered model and normalized
cocycles. The correction is exactly $\overline I_1$; equivalently,
$\kappa_{12}=\lambda_{21}+\overline I_2$.
For $t_i=\iota_i\eta_2\eta_3$ and $t_{12}=w\eta_3$, the complete
normalization is
\begin{equation}\label{wedge:eq:normalized-table}
\begin{array}{c|ccccc}
 &\beta_1&\beta_2&t_1&t_2&t_{12}\\\hline
 I_1&1&0&0&0&0\\
 I_2&0&1&0&0&0\\
 \kappa_1&0&0&1&0&0\\
 \kappa_2&0&0&0&1&0\\
 \kappa_{12}&0&0&0&0&1
\end{array}.
\end{equation}
For comparison, the uncorrected values are
\begin{equation}\label{wedge:eq:raw-free}
\begin{array}{c|cc}
 &\beta_1&\beta_2\\\hline
 \lambda_{11}&0&0\\
 \lambda_{22}&0&0\\
 \lambda_{12}&1&0\\
 \lambda_{21}&0&1
\end{array}.
\end{equation}

Use the three-term local expression \eqref{modtwo:eq:local} for
each $Q(p)$, adding $p_{11}[012]B[234]$ for the mixed formula.
Only source cochain equations and local sums are needed; the circle
bundle enters the proof, not the computational input.
Theorem~\ref{thm:algorithm} gives linear arithmetic evaluation on
a supplied shelling. Integral primitives for $I_1,I_2$ can be
reduced modulo two and reused in \eqref{wedge:eq:primitives}.

\section{Comparison with Novikov's differential-form expressions}
\label{sec:novikov}

Choose normalized polynomial $2$-forms $\omega_a,\omega_b$ on the
two-dimensional target $X$. Their products vanish identically.
For a simplicial map from $S^4$, use the notation
\[
 A=f^*\omega_a,\quad B=f^*\omega_b,\quad
 \dd U=A,\quad\dd V=B,
\]
and define
\begin{equation}\label{eq:Novikov}
 N_1(f)=\int_{S^4}A\wedge U\wedge V,\qquad
 N_2(f)=\int_{S^4}B\wedge U\wedge V.
\end{equation}
These are the two expressions appearing in Novikov's example
\cite[\S3, formula~(25)]{Novikov}, interpreted here in polynomial forms
on the wedge. Their relation to the normalized integral coordinates is
\begin{equation}\label{eq:N-I}
 \boxed{\ I_1=N_1,\qquad I_2=-N_2.\ }
\end{equation}
We give both a sign calculation and a normalization check.

\subsection{Integration by parts}
Choose $2$-forms $P,Q$ satisfying
$\dd P=U\wedge A$ and $\dd Q=V\wedge B$. Stokes' formula gives
\begin{align}
 \int_{S^4}P\wedge B
   &=-\int_{S^4}A\wedge U\wedge V=-N_1(f),\label{eq:PB}\\
 \int_{S^4}Q\wedge A
   &=\phantom{-}\int_{S^4}B\wedge U\wedge V=N_2(f).
   \label{eq:QA}
\end{align}
For the second identity, the interchange of the two degree-one forms
$V$ and $U$ contributes a minus sign.

These formulas are examples of Section~\ref{sec:forms}. Take
\[
 A_0=\Q[a,b]/(a^2,ab,b^2),\quad |a|=|b|=2,
\]
with zero differential, and adjoin generators $u,v,p,q$ of degrees
$1,1,2,2$, with $\dd u=a$, $\dd v=b$, $\dd p=ua$, $\dd q=vb$.
The elements $pb$ and $qa$ are closed of degree four. Thus their
periods, and hence $N_1,N_2$, are independent of primitive choices
and homotopy invariant. Additivity follows from Lemma~\ref{lem:invariance-package}.

\subsection{Boundary-of-product calculation}
There is a direct way to determine the values without treating
integration as a multiplicative cochain map. For a based map
$g:S^3\to X$, write
\[
 H_{aa}(g)=\int U_g A_g,\quad
 H_{ab}(g)=\int U_g B_g,\quad
 H_{ba}(g)=\int V_g A_g,\quad
 H_{bb}(g)=\int V_g B_g.
\]
Here wedge signs are suppressed. Integration by parts gives
$H_{ab}=H_{ba}$. The map $w$ is represented on
$\partial(D^2\times D^2)$. Extend its two pulled-back forms as the
normalized area forms from the two factors. Stokes' formula yields
\begin{equation}\label{eq:binary-periods}
 H_{aa}(w)=H_{bb}(w)=0,\qquad
 H_{ab}(w)=H_{ba}(w)=1.
\end{equation}

Represent $g$ by a map $(D^3,\partial D^3)\to(X,*)$ and take
$U_g,V_g$ vanishing tangentially on $\partial D^3$. Such relative
primitives exist because $H^2(D^3,\partial D^3;\Q)=0$.
On $D^2\times D^3$, let $a_0=\dd u_0$ be a normalized area form
on $D^2$. For $[\iota_1,g]$, extend the boundary forms by
\[
 A=a_0+A_g,\quad B=B_g,\quad
 U=u_0+U_g,\quad V=V_g.
\]
Only their restrictions to the boundary need to be pullbacks from $X$.
In the interior, Stokes' formula and the dimensions of the factors give
\begin{align*}
 \int_{\partial(D^2\times D^3)}AUV
    &=2H_{ba}(g)-H_{ab}(g)=H_{ab}(g),\\
 \int_{\partial(D^2\times D^3)}BUV
    &=H_{bb}(g).
\end{align*}
For example, $\dd(AUV)=A^2V-AUB$; its surviving terms are
$2a_0A_gV_g-a_0U_gB_g$.
Interchanging the roles of the factors' target inclusions gives
\begin{equation}\label{eq:outer-N}
 \begin{array}{c|cc}
       & N_1 & N_2\\\hline
 [\iota_1,g]&H_{ab}(g)&H_{bb}(g)\\
 {}[\iota_2,g]&-H_{aa}(g)&-H_{ba}(g).
 \end{array}
\end{equation}
Substituting \eqref{eq:binary-periods} gives
\[
 (N_1,N_2)(\beta_1)=(1,0),\qquad
 (N_1,N_2)(\beta_2)=(0,-1).
\]
Both sides of \eqref{eq:N-I} are additive homotopy invariants with
values in $\Q$, and therefore annihilate torsion. The decomposition
\eqref{eq:Hilton} and these values prove \eqref{eq:N-I} for every
map. In particular, these normalized rational-form integrals are
integers for this target. Equations \eqref{eq:PB}--\eqref{eq:QA}
also identify the two raw form periods with $J_1,J_2$.

\begin{remark}
The cochain formulas use second-stage primitives $p,q$. They do not
assume that replacing each wedge product in \eqref{eq:Novikov} by an
Alexander--Whitney product gives the same invariant: graded
commutativity is not a cochain identity. The comparison above avoids
that assumption by evaluating both pairs on integral generators.
\end{remark}

\section{Complements: lattices, corrections, and other sources}\label{sec:extensions}

\subsection{The lattice of integral bar periods}
\label{subsec:period-lattice}
Integral values and integral coefficients in a bar formula are
different requirements. For $X_r=\bigvee_rS^2$, $r\ge1$, let
\begin{equation}\label{eq:period-lattice}
 \mathcal L_m(X_r)=\operatorname{im}\left(
 H^{m-1}(B C^*(X_r;\Z))\xrightarrow{\eta_B}
 \Hom(\pi_m(X_r),\Z)\right),\qquad m\ge2.
\end{equation}
The bar complex uses desuspended positive-degree cochains. In the
model with generators $a_i$ of degree two and zero products, its
degree-$m-1$ classes are integral combinations of words of length
$m-1$. Their periods can be evaluated by successive primitive
equations. Rationally normalized formulas need not belong to the
lattice \eqref{eq:period-lattice}, even if their values are integers.

Write
\begin{equation}\label{eq:witt}
 w_\ell(r)=\frac1\ell\sum_{d\mid\ell}\mu(d)r^{\ell/d}
\end{equation}
for the number of basic Hilton words of weight $\ell$; $\mu$ is the
M\"obius function.

\begin{proposition}[Integral period lattice]
\label{prop:period-lattice}
For $m\ge2$,
\begin{equation}\label{eq:lattice-cokernel}
 \frac{\Hom(\pi_m(X_r),\Z)}{\mathcal L_m(X_r)}
 \cong
 \begin{cases}
 (\Z/2)^{w_{(m-1)/2}(r)},&
 m\equiv3\pmod4,\ (m+1)/2\notin\{2,4,8\},\\
 0,&\text{otherwise}.
 \end{cases}
\end{equation}
The free rank of $\pi_m(X_r)$ is
\begin{equation}\label{eq:wedge-free-rank}
 w_{m-1}(r)+
 \begin{cases}
 w_{(m-1)/2}(r),&m\equiv3\pmod4,\\
 0,&\text{otherwise}.
 \end{cases}
\end{equation}
\end{proposition}

\begin{proof}
The bar pairing is evaluation of $H^{m-1}(\Omega X_r;\Z)$ on
the adjoint sphere, by the integral bar--cobar comparison
\cite{AdamsCobar} and \cite[Proposition~1.5]{SW}. The
Hilton--Milnor loop-space decomposition \cite{Hilton,Milnor} gives
\[
 \Omega X_r\simeq\prod_{\text{basic }w}'\Omega S^{|w|+1}.
\]
The product is weak, and only finitely many factors contribute in
each degree. A cohomology class from any factor extends by the
projection onto that factor. By the integral K\"unneth theorem,
all remaining terms are products of positive-degree classes from
different factors; they evaluate to zero on a sphere. Consequently,
both the evaluation image and its cokernel split into their
spherical contributions.

For $S^d$, the only degrees with a free homotopy summand are $m=d$
and, when $d$ is even, $m=2d-1$. In the first degree evaluation is
the degree homomorphism, with image $\Z$. In the second it is the
classical Hopf invariant. Its image is $\Z$ for $d=2,4,8$ and
$2\Z$ for other even $d$: the Whitehead square has Hopf invariant
$\pm2$, and Adams' theorem excludes Hopf invariant one in the
remaining dimensions \cite{Adams}. This spherical cokernel is also
recorded in \cite[\S1.3]{SW}.

There are $w_{d-1}(r)$ factors $S^d$. A nontrivial cokernel therefore
occurs precisely when $d=(m+1)/2$ is even and is not $2,4,8$,
which proves \eqref{eq:lattice-cokernel}. Counting the two possible
free spherical contributions gives \eqref{eq:wedge-free-rank}.
\end{proof}

\begin{example}[The first index obstruction for two spheres]
\label{ex:index64}
For $X_2=S^2\vee S^2$, one has $w_{10}(2)=99$ and $w_5(2)=6$.
Thus
\[
 \pi_{11}(X_2)/\Tor\pi_{11}(X_2)\cong\Z^{105},\qquad
 \mathcal L_{11}(X_2)\cong\Z^{99}\oplus(2\Z)^6
 \ \subset\ \Z^{105},
\]
where the inclusion is written in Hilton coordinates. The index
is $64$. The six even coordinates come from the six $S^6$ factors.
For $m<11$ the lattice has index one. In degree $15$ it again has
index one because the relevant sphere is $S^8$. Dividing the six
even coordinate periods in degree $11$ by two gives integer-valued
functionals, but uses rational bar classes. This explains why the
absence of a factor $1/2$ in degree four is not a universal statement
about integral bar representatives.
\end{example}

Proposition~\ref{prop:period-lattice} is a consequence of the
classical decomposition and Hopf invariant one theorem. Its role here
is to make the integral normalization question explicit for the
family containing our example. It gives the cokernel in
\cite[Problem~11]{Sinha} for $X_r$; the kernel of the bar Hopf
pairing is a different question.

\subsection{A third-order formula with correction terms}
\label{subsec:corrections}
For this subsection, use an associative integral cochain model whose
cup product is natural under pullback, for example normalized
cochains on simplicial sets. This ensures compatibility on a
homotopy cylinder. Let $a,b,c$ be closed cochains of degrees
$p,q,s\ge2$ on $L$. Suppose cochains $e,g,t$ have been chosen with
\begin{equation}\label{eq:correction-data}
 \delta e=a\sm b,\qquad \delta g=b\sm c,\qquad
 \delta t=e\sm c-(-1)^p a\sm g.
\end{equation}
All three correction cochains are integral. Their degrees are
$p+q-1$, $q+s-1$, and $N=p+q+s-2$,
respectively. The last right-hand side is closed, but its exactness
is an additional hypothesis.

For $f:S^N\to L$, write $A,B,C,E,G,T$ for the pullbacks, and choose
\begin{equation}\label{eq:corrected-primitives}
 \delta U=A,\qquad \delta P=U\sm B-E.
\end{equation}
The two equations have integral solutions: their right-hand sides
are closed in intermediate degrees.

\begin{proposition}[Corrected third-order period]
\label{prop:corrected-period}
For the fixed data \eqref{eq:correction-data},
\begin{equation}\label{eq:corrected-period}
 J_{a,b,c;e,g,t}(f)
 =\pair{P\sm C+(-1)^p U\sm G+T}{[S^N]}
\end{equation}
is an integer-valued homomorphism on $\pi_N(L)$, independent of
the choices in \eqref{eq:corrected-primitives}. It is unchanged by
the simultaneous replacements
\begin{equation}\label{eq:coherent-correction-change}
 e'=e+\delta\alpha,\quad g'=g+\delta\beta,\quad
 t'=t+\alpha\sm c-a\sm\beta+\delta\gamma.
\end{equation}
\end{proposition}

\begin{proof}
Suppress cup signs and put $\Omega=PC+(-1)^pUG+T$. The Leibniz
rule gives
\[
 \delta\Omega=(UB-E)C+(-1)^pAG-UBC+EC-(-1)^pAG=0.
\]
This identity holds also on the homotopy cylinder of dimension $N+1$;
it is not merely dimensional closedness on $S^N$.

The primitive equations have degrees $p$ and $p+q-1$, both in
$[2,N-1]$. Lemma~\ref{lem:invariance-package} gives primitive
independence, homotopy invariance, and additivity.

For \eqref{eq:coherent-correction-change}, choose
$P'=P-f^*\alpha$. Direct substitution gives
\[
 \Omega'-\Omega=-\delta(U\sm f^*\beta)+\delta f^*\gamma,
\]
which proves the final assertion.
\end{proof}

For $p=q=s=2$, the formula is
\[
 \delta u=A,\qquad\delta P=u\sm B-E,\qquad
 J(f)=\pair{P\sm C+u\sm G+T}{[S^4]}.
\]
When $e=g=t=0$, this reduces to the raw word period $J_{ijk}$;
the normalization in \eqref{eq:many-primitives} is $C_{ijk}=-J_{ijk}$.
The construction is an explicit instance of bar weight reduction;
compare \cite[Examples~1.9--1.10]{SW}. The displayed formula includes
corrections for both adjacent products with signs for arbitrary
degrees.

For fixed $e,g$, the class
$[e\sm c-(-1)^p a\sm g]\in H^{N+1}(L;\Z)$ obstructs the choice
of $t$. It is a representative of the corresponding triple Massey
product, with the convention of \eqref{eq:correction-data}. Its
nonvanishing obstructs this particular word formula; obstruction
classes may cancel in a linear combination of words. Moreover, a
change $t\mapsto t+\theta$, $\delta\theta=0$, changes the period by
the primary pairing $\pair{f^*\theta}{[S^N]}$. Independence from
arbitrary correction data is therefore not asserted.

\subsection{Other source complexes and primitive spaces}
\label{subsec:other-sources}
The elementary statements about primitive choices have useful forms
without a sphere assumption.

\begin{proposition}\label{prop:source-vanishing}
Let $M$ be a closed oriented triangulated $m$-manifold. In the finite
period data of Section~\ref{sec:forms}, write $k_j=|u_j|$. If
\[
 H^{k_j}(M;\Q)=H^{k_j+1}(M;\Q)=0\qquad\text{for every }j,
\]
the same construction defines a rational invariant of homotopy
classes $[M,|L|]$, independent of all primitive choices. Each
primitive step still admits the exact discrete realization
\eqref{eq:discrete-stage}.
\end{proposition}

\begin{proof}
The groups $H^{k_j+1}(M;\Q)$ ensure existence of the successive
primitives. To compare choices at the two ends of a homotopy, use
\[
 H^{k_j+1}(M\times I,M\times\partial I;\Q)
 \cong H^{k_j}(M;\Q)=0.
\]
The proof of Lemma~\ref{lem:cylinder} applies without other changes.
Whitney interpolation and the Dupont identity give the discrete
realization on $M$ as before.
\end{proof}

No group structure on $[M,|L|]$ is assumed. Rational homology spheres
are a special case already noted by Sullivan
\cite[\S11, p.~313]{Sullivan}. Theorem~\ref{thm:choices-dimension} describes the primitive
spaces, and Proposition~\ref{prop:source-vanishing} gives the
vanishing conditions needed for the period.

\section{Hopf attachments: finite coefficients and integral normalization}
\label{sec:hopf-attachments}

The family $Y_n=S^2\cup_{n\eta}e^4$ combines a nonzero cup
product with an attaching parameter. It gives integral and finite-coefficient applications of the
discrete method in degrees three, four, and five. The mod-$n$
formula uses an integral relation on the target; the mod-two
formula uses a functional square on its circle bundle.

\subsection{Target data and the two formulas}
Fix the Hopf map $\eta:S^3\to S^2$ with Hopf invariant $+1$ and
orient the attached four-cell so that
\begin{equation}\label{yn:eq:ring}
 H^*(Y_n;\Z)=\Z[a,b]/(a^2-nb,ab,b^2),\qquad |a|=2,\quad |b|=4.
\end{equation}
Here $n\eta$ means multiplication in $\pi_3(S^2)$, or precomposition
with a degree-$n$ map of $S^3$. It does not mean postcomposition
with a degree-$n$ map of $S^2$, which would give $n^2\eta$.
The mapping-cone definition of the Hopf invariant gives
\eqref{yn:eq:ring}; see \cite[\S4.B]{Hatcher}.

Choose a finite four-dimensional simplicial model $L_n\simeq Y_n$,
with integral cocycles, again denoted $a,b$, representing these
generators. Fix an integral cochain $c\in C^3(L_n;\Z)$ with
\begin{equation}\label{yn:eq:relation}
 \delta c=a\sm a-nb.
\end{equation}
This cochain exists because \eqref{yn:eq:ring} is an integral relation.
Use compatible vertex orders for simplicial maps, so that the
Alexander--Whitney product is strictly natural. Products of target
cochains of total degree greater than four vanish identically.

For a simplicial map $f:S^k\to L_n$, write
$A=f^*a$, $B=f^*b$, $C=f^*c$. In both cases $k=3,5$, choose an
integral cochain $u$ of degree one with $\delta u=A$.
Define
\begin{align}
 \tau_n(f)&=\pair{u\sm A-C}{[S^3]}\pmod n,
       &&f:S^3\to Y_n,\label{yn:eq:tau}\\
 h_n(f)&=\pair{u\sm B}{[S^5]},
       &&f:S^5\to Y_n,\label{yn:eq:h}\\
 q_n(f)&=\pair{u\sm A\sm A}{[S^5]},
       &&f:S^5\to Y_n.\label{yn:eq:q}
\end{align}
As usual, continuous maps are represented simplicially after suitable
subdivision. The finite-cochain formulas represent the corresponding
functional cup products, so their values are compatible with
subdivision and change of cochain model; compare \cite{Steenrod} and \cite[\S1]{SW}.

\begin{theorem}[Periods for Hopf attachments]\label{yn:thm:main}
For every $n\ge1$, the following statements hold.
\begin{enumerate}
\item Formula~\eqref{yn:eq:tau} is a well-defined additive invariant and
gives an isomorphism $\tau_n:\pi_3(Y_n)\to\Z/n$. If
$i:S^2\to Y_n$ is the bottom-cell inclusion, then
$\tau_n(i\eta)=1\pmod n$.
\item Formula~\eqref{yn:eq:h} is an integer-valued homotopy invariant,
independent of the primitive and the representatives of $a,b$.
It induces an isomorphism
\[
 h_n:\pi_5(Y_n)/\Tor\pi_5(Y_n)\longrightarrow\Z.
\]
In particular, there is a map $\gamma_n:S^5\to Y_n$ with
$h_n(\gamma_n)=1$, for every $n\ge1$.
\item The two degree-five formulas satisfy
\begin{equation}\label{yn:eq:normalization}
 q_n=n h_n,\qquad
 h_n(\pi_5(Y_n))=\Z,\qquad q_n(\pi_5(Y_n))=n\Z.
\end{equation}
\end{enumerate}
\end{theorem}

Thus the mixed period needs no denominator. If only the degree-two
generator is used, the primitive integral coordinate is $q_n/n$.
This quotient is integer-valued on all maps, although the displayed
formula has a rational coefficient. In contrast, $h_n$ is already
represented by an integral bar class, namely the two-letter class
$a|b$, up to the convention for the sign of the bar pairing.

\subsection{Invariance and the finite-coefficient period}
Put $\Omega_3=uA-C$ and $\Omega_5=uB$. The target relations give
\begin{equation}\label{yn:eq:dtau}
 \delta\Omega_3=nB,\qquad\delta\Omega_5=AB=0
\end{equation}
on every source. Lemma~\ref{lem:invariance-package} proves
primitive independence and additivity, and homotopy invariance
modulo $n$ for $\tau_n$ and over $\Z$ for $h_n$.

Here are also explicit representative-change formulas. Replace
\[
 a'=a+\delta x,\qquad b'=b+\delta y,
 \qquad |x|=1,\quad |y|=3.
\]
A compatible relation cochain is
\begin{equation}\label{yn:eq:cchange}
 c'=c+x a+a x+x\delta x-ny.
\end{equation}
Write $X=f^*x$, $Y=f^*y$, and use $u'=u+X$. Then
\begin{align}
 (u'A'-C')-(uA-C)&=-\delta(uX)+nY,\label{yn:eq:tauchange}\\
 u'B'-uB&=-\delta(uY).\label{yn:eq:hchange}
\end{align}
In the second identity, products pulled back from target degrees
greater than four have been set to zero. A different choice of $c'$
with the same coboundary differs by a coboundary, since
$H^3(Y_n;\Z)=0$. Consequently \eqref{yn:eq:tau} is independent of all
these choices modulo $n$, and \eqref{yn:eq:h} is independent over $\Z$.

Ordered pullback commutes with these formulas. On common
subdivisions the representative-change identities compare choices
for the same marked classes, while
Lemma~\ref{lem:invariance-package} compares simplicial
approximations of homotopies. Thus the invariants are independent
of the marked four-dimensional model as well.

The pair $(Y_n,S^2)$ is three-connected, and the relative Hurewicz
map identifies $\pi_4(Y_n,S^2)$ with $\Z$. Its boundary sends the
relative four-cell generator to $n\eta$. The exact sequence gives
\begin{equation}\label{yn:eq:pi3}
 \pi_3(Y_n)=\pi_3(S^2)/\langle n\eta\rangle\cong\Z/n.
\end{equation}
On $i\eta$, the cochain $C$ restricts to zero, since the map factors
through the two-dimensional bottom sphere. Formula~\eqref{yn:eq:tau}
therefore reduces to the usual Hopf invariant, with value one. This
proves the first part of Theorem~\ref{yn:thm:main}.

\subsection{A circle bundle and primitive normalization}
Let $p_n:E_n\to Y_n$ have first Chern class $a$, and put
$M_n=S^3\cup_n e^4$; $M_1$ is contractible.

\begin{lemma}[Bundle facts]\label{yn:lem:bundle-splitting}
For $n\ge1$, the bundle restricts to the positive Hopf bundle over
the bottom sphere, and
\begin{equation}\label{yn:eq:pi-bundle}
 \pi_k(E_n)\cong\pi_k(Y_n)\ (k\ge3),\qquad
 \pi_1(E_n)=\pi_2(E_n)=0.
\end{equation}
Every map $S^k\to Y_n$, $k\ge3$, lifts uniquely up to homotopy;
homotopies lift with any initial lift. There is a splitting
\begin{equation}\label{yn:eq:splitting}
 E_n\simeq M_n\vee S^5
\end{equation}
compatible with the bottom $S^3$. The sphere summand is oriented
by the positive four-cell and circle fiber. Finally,
\begin{equation}\label{modtwo:eq:pullback4}
 H_4(E_n;\Z)=H_4(M_n;\Z)=0,\qquad
 H^4(E_n;\Z)=H^4(M_n;\Z)=\Z/n.
\end{equation}
\end{lemma}

\begin{proof}
The boundary $\pi_2(Y_n)\to\pi_1(S^1)$ is multiplication by one,
so the bundle sequence proves \eqref{yn:eq:pi-bundle}.
The obstruction and ambiguity of lifting $S^k$ are $H^2(S^k;\Z)$
and $H^1(S^k;\Z)$, both zero for $k\ge3$.
Choose $g_n:S^3\to S^3$ of degree $n$ and represent the attaching
map by $\eta g_n$. Trivializing the bundle over the four-cell gives
the pushout description
\begin{equation}\label{yn:eq:pushout}
 E_n=S^3\cup_{F_n}(D^4\times S^1),\qquad
 F_n(x,z)=g_n(x)z\quad(x\in\partial D^4).
\end{equation}
Here $S^3$ is the group of unit quaternions, $S^1$ is its complex
unit subgroup, and the Hopf action is right multiplication.

The based loop $z\mapsto z$ in $S^3$ is null-homotopic. An explicit
based contraction is, for $0\le t\le\pi/2$,
\[
 q_t(z)=(\cos t+\sin t\,j)^{-1}
               (\cos t\,z+\sin t\,j).
\]
Both factors are unit quaternions, and
$q_0(z)=z$, $q_{\pi/2}(z)=1$, $q_t(1)=1$.
Thus $F_n$ is homotopic, relative to $S^3\times\{1\}$, to
$F'_n(x,z)=g_n(x)$. Homotopic gluing maps give homotopy equivalent
pushouts because the boundary inclusion is a cofibration.

Attach $D^4\times\{1\}$ first. The resulting space is $M_n$.
The remaining relative cell is a five-cell, viewed as
$D^4\times[0,1]$ with its two ends attached by the same characteristic
map $\chi:D^4\to M_n$, and its side by $g_n$. Its boundary map
extends over the five-ball by $(x,t)\mapsto\chi(x)$. Hence the
five-cell is attached null-homotopically, proving \eqref{yn:eq:splitting}.
The construction preserves the bottom sphere and fixes the
relative top-cell orientation. The cellular differential
$C_4(M_n;\Z)\to C_3(M_n;\Z)$ is multiplication by $n$,
which proves both statements in \eqref{modtwo:eq:pullback4}.
\end{proof}

\begin{lemma}\label{yn:lem:lift-period}
There is a primitive class $\beta_n\in H^5(E_n;\Z)$ such that
for every lift $\widetilde f:S^5\to E_n$ of $f:S^5\to Y_n$,
\begin{equation}\label{yn:eq:lift-pairing}
 h_n(f)=\pair{\widetilde f^*\beta_n}{[S^5]}.
\end{equation}
Its sign is fixed by fiber integration $p_{n!}\beta_n=b$.
\end{lemma}

\begin{proof}
Use compatible cochain models for the bundle projection. Since
$H^2(E_n;\Z)=0$, choose $w$ with $\delta w=p_n^*a$.
The transgression convention for the positive Hopf fiber identifies
the restriction of $w$ to that fiber with its positive generator.
The degree-five cochain $w\sm p_n^*b$ is closed: its differential
is $p_n^*(a\sm b)=0$ in the four-dimensional target model.
Set $\beta_n=[w\sm p_n^*b]$.

For completeness, the integral Serre spectral sequence has two
rows, and its differential is multiplication by $a$. The term
$E_2^{4,1}=H^4(Y_n;\Z)\otimes H^1(S^1;\Z)=\Z$ receives no
differential and has no nonzero outgoing differential. It is the
only term of total degree five. The leading term of
$w\sm p_n^*b$ is the product of $b$ with the positive fiber
generator. Therefore its edge image is $b$, so it generates
$H^5(E_n;\Z)$. Equivalently, the Gysin map
$p_{n!}:H^5(E_n;\Z)\to H^4(Y_n;\Z)$ is an isomorphism and
sends $\beta_n$ to $b$.

With
$u=\widetilde f^*w$, its evaluation is exactly
\eqref{yn:eq:h}. Any other primitive gives the same value.
\end{proof}

These arguments may be implemented with finite simplicial models
of the projection and their compatible approximations. The
transgression description identifies the resulting class
independently of those choices; it does not assume that integration
of differential forms is a multiplicative cochain map.

\begin{proof}[Completion of the normalization proof]
By Lemma~\ref{yn:lem:bundle-splitting}, choose
$s_n:S^5\to E_n$ representing the positive sphere summand and put
$\gamma_n=p_n s_n$. Lemma~\ref{yn:lem:lift-period} gives
$h_n(\gamma_n)=1$.

The Moore space $M_n$ is rationally contractible, while
$\pi_5(M_n\vee S^5)\cong\pi_5(M_n)\oplus\Z$ in this degree.
The first group is finite. Thus $\pi_5(Y_n)$ has free rank one,
and a surjective homomorphism to $\Z$ has kernel precisely its
torsion subgroup.

Finally, \eqref{yn:eq:relation} gives the cochain identity
\[
 \delta(uC)=AC-u\delta C=-uAA+nuB.
\]
Here $AC=f^*(ac)=0$ by the target dimension. Evaluating on $S^5$
proves $q_n=nh_n$, and surjectivity of $h_n$ proves all image
statements in \eqref{yn:eq:normalization}.
\end{proof}

The polynomial-form versions have the same normalization. For
normalized closed forms $\alpha,\beta\in\PL(L_n)$ representing
the rational images of $a,b$, choose
$\dd\xi=\alpha^2-n\beta$ and $\dd U=f^*\alpha$. Then
\[
 h_n(f)=\int_{S^5}U\wedge f^*\beta,\qquad
 q_n(f)=\int_{S^5}U\wedge(f^*\alpha)^2=n h_n(f).
\]
Fiber integration on $E_n$ fixes the unit value in the same way.
These are exact homotopy periods, rather than numerical
approximations to them.

\subsection{Dependence on the attaching integer}
For $n\ne0$, a rational minimal model is
\begin{equation}\label{yn:eq:minimal}
 (\Lambda(x_2,z_5),\dd x=0,\dd z=x^3).
\end{equation}
Indeed, send $x$ to a normalized polynomial two-form representing
$a$ and $z$ to zero. The cube of that form vanishes on the
four-dimensional target, and the map induces an isomorphism on
rational cohomology because $a^2=nb$ and $n\ne0$.
Consequently,
\[
 \pi_k(Y_n)\otimes\Q\cong
 \begin{cases}\Q,&k=2,5,\\0,&k\ne2,5.\end{cases}
\]
Besides the primary degree-two invariant, $h_n$ is the only
independent rational homotopy period. A map $S^4\to Y_n$ has zero
evaluation on $b$: pulling back $a^2=nb$ proves this immediately.

The marking $x\mapsto a$ makes the cubic period of
\eqref{yn:eq:minimal} equal to $q_n$. Its value lattice is $n\Z$.
Thus the rational models agree, but the integral normalization of
this marked cubic expression depends on $n$.

The full lattice of integral bar periods in degree five is already
the entire dual of the free homotopy quotient, since it contains
$h_n$. The sublattice generated by the cubic expression $q_n$ has
index $n$. These are distinct statements about different families
of formulas.

\begin{proposition}[Maps between the targets]\label{yn:prop:maps}
Let $m,n\ge1$. A cellular map $F:Y_m\to Y_n$ whose restriction to
the bottom sphere has degree $d$ exists if and only if
$n\mid md^2$. For such a map, put $e=md^2/n$. Then
\begin{equation}\label{yn:eq:map-degrees}
 F^*a_n=d a_m,\qquad F^*b_n=e b_m.
\end{equation}
Its action on the periods is
\begin{align}
 \tau_n(Ff)&=d^2\tau_m(f)\pmod n,
       &&f:S^3\to Y_m,\label{yn:eq:tau-naturality}\\
 h_n(Ff)&=de\,h_m(f)=\frac{md^3}{n}\,h_m(f),
       &&f:S^5\to Y_m.\label{yn:eq:h-naturality}
\end{align}
\end{proposition}

\begin{proof}
Postcomposition of $\eta$ by a degree-$d$ map of $S^2$ represents
$d^2\eta$. Hence the obstruction to extending over the four-cell
is $md^2\eta$ in $\pi_3(Y_n)=\Z/n$, giving the divisibility
condition and its sufficiency. The cup relation forces
$md^2=ne$, and thus \eqref{yn:eq:map-degrees}.

The action on the generator $i\eta$ is multiplication by $d^2$,
which proves \eqref{yn:eq:tau-naturality}. This map on residue classes
is well defined because $n\mid md^2$. For the mixed period,
representative independence allows the pulled-back cocycles in
\eqref{yn:eq:map-degrees} to be used. Its two factors scale by $d$
and $e$, respectively, proving \eqref{yn:eq:h-naturality}.
\end{proof}

In particular, there is a map $\varphi:Y_n\to Y_1=\mathbb CP^2$ with
bottom degree one and top degree $n$. It induces multiplication
by $n$ on the free fifth homotopy group. There is also a map
$\psi:Y_1\to Y_n$ with bottom and top degrees both $n$; it induces
multiplication by $n^2$. Their composite has bottom degree $n$ and
acts by $n^3$ on $\pi_5(\mathbb CP^2)$, as expected.

The case $n=0$ is different: $Y_0=S^2\vee S^4$. The mixed
degree-five period is still primitive, and $q_0=0$, but the target
has additional rational homotopy periods. Negative $n$ can be
treated by reversing the four-cell orientation; the index of the
cubic sublattice is $|n|$.

\subsection{Discrete evaluation and scope}
For fixed target data $a,b,c$, both formulas require just one
primitive equation $\delta u=f^*a$. For $\tau_n$, evaluate
$u\sm f^*a-f^*c$ on the oriented three-sphere and reduce modulo
$n$. For $h_n$, evaluate $u\sm f^*b$ on the oriented five-sphere.
The primitive operator in Theorem~\ref{thm:algorithm} applies
in degree two.

\subsection{The mod-two invariant on the bundle}\label{sec:modtwo}
For even $n$, the splitting in Lemma~\ref{yn:lem:bundle-splitting}
gives a unique nonzero class $\xi_n\in H^3(E_n;\F)$, and
$\Sq^2\xi_n=0$. Define the invariant intrinsically by
\[
 \kappa_n(f)=\mathfrak s_{\xi_n}(\widetilde f),
 \qquad f:S^4\to Y_n,
\]
where $\widetilde f$ is a lift to $E_n$.
For a discrete formula, choose $\xi\in Z^3(E_n;\F)$ representing
$\xi_n$ and $R\in C^4(E_n;\F)$ with $\delta R=\xi\sm_1\xi$.
With $T=\widetilde f^*\xi$ and $\delta v=T$, set
\begin{equation}\label{modtwo:eq:bundleformula}
 \kappa_n(f)=\pair{Q(v)+\widetilde f^*R}{[S^4]}.
\end{equation}

Alternatively, fix a homotopy projection $r_n:E_n\to M_n$ from
the splitting and a normalized $\theta\in Z^3(M_n;\F)$ in a
four-dimensional model. For $g=r_n\widetilde f$, the formula is
\begin{equation}\label{modtwo:eq:kappa}
 T=g^*\theta,\qquad\delta v=T,\qquad
 \kappa_n(f)=\pair{Q(v)}{[S^4]}.
\end{equation}
The correction disappears here because $\theta\sm_1\theta=0$
by the dimension of the Moore target.

\begin{theorem}[Detection of the fourth-homotopy torsion]
\label{modtwo:thm:main}
For positive even $n$, these formulas define an additive homotopy
invariant independent of all cochain choices and the lift, with
\begin{equation}\label{modtwo:eq:unit}
 \kappa_n:\pi_4(Y_n)\xrightarrow{\cong}\Z/2,
 \qquad\kappa_n(i_n\eta_2\eta_3)=1.
\end{equation}
For positive odd $n$, $\pi_4(Y_n)=0$.
Formula~\eqref{modtwo:eq:bundleformula} requires a simplicial lift
and the fixed bundle cochains $\xi,R$ as input. Formula
\eqref{modtwo:eq:kappa} instead requires the resulting map $g$
to the Moore model and its cocycle $\theta$.
The theorem does not construct these inputs from $f$ alone.
\end{theorem}

\begin{proof}
The inclusion $M_n\to M_n\vee S^5$ is an isomorphism on $\pi_4$.
Since $M_n$ is two-connected, Freudenthal identifies $\pi_4(M_n)$
with its stable group \cite[Corollaries~4J.3--4J.4]{Hatcher}.
The stable degree-$n$ cofiber sequence gives
\[
 \Z/2\xrightarrow{\,n\,}\Z/2\longrightarrow\pi_4(M_n)
 \longrightarrow\Z\xrightarrow{\,n\,}\Z.
\]
The last arrow is injective for $n\ge1$, so
\begin{equation}\label{modtwo:eq:pi4}
 \pi_4(Y_n)\cong\pi_4(M_n)\cong\Z/\gcd(n,2).
\end{equation}
For even $n$, the generator $j_n\eta_3$ in the Moore space maps
under the bundle projection to $i_n\eta_2\eta_3$.

By Lemma~\ref{yn:lem:bundle-splitting}, the lift is unique up to
homotopy and $H_4(E_n;\Z)=0$. Lemma~\ref{lem:functional-square}
therefore applies with zero indeterminacy and proves invariance,
additivity, and the formula \eqref{modtwo:eq:bundleformula}.
Every Moore projection pulls its unique nonzero degree-three
class back to $\xi_n$, so naturality gives
\eqref{modtwo:eq:kappa}, independently of that projection.
On the bottom sphere $j_n:S^3\to M_n$, the class $\theta$ pulls
back to the normalized generator. The unit assertion in
Lemma~\ref{lem:functional-square} gives
$\kappa_n(i_n\eta_2\eta_3)=1$, proving the isomorphism.
\end{proof}

The vanishing in \eqref{modtwo:eq:pullback4} concerns integral
\emph{homology}. Reducing $g_*[S^4]=0$ modulo two makes all
degree-four pullback pairings zero. It does not assert
$H_4(M_n;\F)=0$, which is false for even $n$.

\subsection{Relation to the mod-\texorpdfstring{$n$}{n} period and computation}
Choose integral $w$ on $E_n$ with $\delta w=p_n^*a$. For even $n$,
\[
 \xi=\overline{w\sm p_n^*a-p_n^*c}
\]
is a mod-two cocycle representing $\xi_n$: its differential is
$\overline{n p_n^*b}=0$, and its evaluation on the bottom Hopf
sphere is one. With $u=\widetilde f^*w$, its pullback is
\[
 T=\overline{u\sm f^*a-f^*c}.
\]
Thus the mod-$n$ cochain is the input of the functional square.
This $T$ can be formed on the source from $f$ and a first primitive
$u$. The remaining correction $\widetilde f^*R$ in
\eqref{modtwo:eq:bundleformula} still uses a lift; omitting it
solely because the source has dimension four is not justified.

For positive even $m,n$ and a map $F:Y_m\to Y_n$ of bottom
degree $d$, Proposition~\ref{yn:prop:maps} requires $n\mid md^2$.
Its action on the torsion invariant is
\begin{equation}\label{modtwo:eq:naturality}
 \kappa_n(Ff)=(d\bmod2)\kappa_m(f).
\end{equation}
Indeed, $F$ takes $i_m\eta_2$ to $d^2i_n\eta_2$;
precomposition with the suspension $\eta_3$ is additive, and
$d^2\equiv d\pmod2$. The unit normalization depends on parity
alone, including both even residue classes modulo four.\footnote{A
different operation distinguishes these residue classes. For the
nonzero classes $x_3,x_4$ of $M_n$ over $\F$,
$\Sq^1x_3=(n/2\bmod2)x_4$. Here $\Sq^1$ is the Bockstein of
$0\to\Z/2\to\Z/4\to\Z/2\to0$; divide the integral cellular
coboundary $n$ by two and reduce modulo two. This does not affect
the zero indeterminacy of the functional $\Sq^2$.}

Once the stated bundle or Moore-model input is supplied, solve
$\delta v=T$ and sum \eqref{modtwo:eq:local}, with the correction
when applicable. Theorem~\ref{thm:algorithm} gives linear arithmetic
cost on a supplied shelling. This evaluation bound includes neither
constructing a lift nor constructing a Moore projection.

\section{Scope and further questions}\label{sec:questions}

The construction separates three kinds of choices: primitives on the
source, representatives of a fixed period class, and a realization
of target algebraic data. The first two are addressed by the
invariance statements above. Lemma~\ref{lem:cylinder} also compares
CDGA-homotopic realizations. More general realization rigidity
requires specifying the allowed changes, as in Novikov's treatment.

Preserving ordinary cohomology alone is insufficient. Let
$Y=S^2\vee S^3$, with inclusions $i,j$, and let
$\eta:S^3\to S^2$ have Hopf invariant one. The self-map defined by
\[
 F i=i,\qquad F j=j+k\,i\eta
\]
is a homology equivalence between simply connected complexes and
hence a homotopy equivalence. It acts trivially on cohomology, but
the Hopf invariant of the projection to $S^2$ is $0$ on $j$ and $k$
on $Fj$. In cochain terms the projection selects a correction
$c$ with $\delta c=a\sm a$. Replacing it by $c+z$, where
$z\in Z^3(Y;\Z)$, changes the Hopf expression by
$-\pair{f^*z}{[S^3]}$. Since $H^3(Y;\Z)\ne0$, the correction
is additional data. Thus ordinary cohomological markings alone
do not determine all homotopy-period coordinates.

The circle-bundle interpretation in Lemma~\ref{lem:circle-raw}
settles the intrinsic meaning and free-part normalization of the
raw two-dimensional invariants. For Hopf attachments, the analogous
construction still requires a lift. A concrete remaining problem
is to express its correction $R$ universally through cup-$i$
operations in $w$ and pulled-back target cochains. Such a formula
would turn $\kappa_n$ into an evaluation from $f$ and source
primitives alone. We do not claim that this step has been achieved.

Other questions concern torsion in higher degrees, more general
cell attachments, and full integral bar-period lattices versus
sublattices generated by prescribed formulas. The distinction
between $h_n$ and $q_n$ illustrates the last problem.

\appendix
\section{Constructing primitives along a shelling}\label{sec:shelling}

The definitions and invariance results above use arbitrary solutions
of the coboundary equations. A supplied shelling gives a convenient
integral choice and an arithmetic bound. The construction proves Theorem~\ref{thm:algorithm} and
extends the classical Hopf-invariant procedure to every intermediate degree.

Let $\sigma_1,\ldots,\sigma_N$ be a shelling of $K$, and put
$K_j=\sigma_1\cup\cdots\cup\sigma_j$. Before the last facet, each
nonempty intersection
$R_j=\sigma_j\cap K_{j-1}$ is a proper union of facets of
$\partial\sigma_j$. Such a union is a cone: there is a vertex $v_j$
belonging to every facet in the union. The last facet may meet the
previous union along its entire boundary.

\begin{proof}[Proof of Theorem~\ref{thm:algorithm}: the primitive operator]
Suppose $b$ has been constructed on $K_{j-1}$ with $\delta b=g$ there.
If $R_j$ is a proper union of boundary facets, choose a common vertex
$v=v_j$; for the first facet choose any vertex. Give value zero to every
new $(r-1)$-face containing $v$. For a new oriented face
$\tau=[t_0,\ldots,t_{r-1}]$ not containing $v$, put
\begin{equation}\label{eq:apex}
 b(\tau)=g([v,t_0,\ldots,t_{r-1}])
   +\sum_{i=0}^{r-1}(-1)^i
      b([v,t_0,\ldots,\widehat t_i,\ldots,t_{r-1}]).
\end{equation}
All values on the right are already determined. Oriented tuples need
not be increasing in this formula; the usual alternating convention
is understood, and a tuple with repeated vertices has value zero.

Here is a verification for all faces at once. Extend the old cochain
arbitrarily to $b'$ on $\sigma_j$, using zero on the new faces. Put
$e=g-\delta b'$. Then $\delta e=0$ and $e|_{R_j}=0$.
For the cone operator $(H_v e)(\tau)=e(v\tau)$, the identity
\[
 \delta H_v+H_v\delta=\id
\]
holds in positive degrees on a simplex. Since $R_j$ is a cone with
vertex $v$, $H_v e$ vanishes on $R_j$. Thus
$b=b'+H_v e$ preserves the old values and satisfies $\delta b=g$.
On new faces this is precisely \eqref{eq:apex}.

If $R_j=\partial\sigma_j$, every face of dimension $r$ or $r-1$
already belongs to $K_{j-1}$, because $r<m$. No new value or equation
is required. Induction proves the assertion.

Only additions and sign changes are used, so integral inputs give
integral outputs. Each facet has a bounded number of faces when $m$
is fixed. With indexed incidence data, each step has bounded cost.
Linearity follows because the shelling and the cone vertices are fixed
independently of $g$.
\end{proof}

This is the same local mechanism as the apex construction in
\cite[Lemma~9]{MS}. The argument does not require the particular relation
between the cochain degree and the dimension occurring in the classical
Hopf invariant. The operator is a right inverse on cocycles; no
multiplicative property is asserted.

\subsection{Arithmetic cost}
Fix the target realization, the finite primitive formula, and the
dimension $m$. Let $N_K$ denote the number of facets of $K$.
Integration, Whitney interpolation, and Dupont's local operator have
bounded cost per simplex for bounded polynomial degree. In a fixed
formula, successive products and uses of $s_D$ give a degree bound
independent of $N_K$. The construction above and
\eqref{eq:P} therefore give an $O(N_K)$ arithmetic evaluation of the
period with $O(N_K)$ storage when a shelling and indexed incidence data
are supplied.

Without a shelling, solving each coboundary system by dense Gaussian
elimination gives $O(M^3)$ arithmetic operations and $O(M^2)$ storage,
where $M$ is the total number of simplices. Only a fixed number of
systems is solved. For the two integral invariants in
Section~\ref{sec:integral}, four primitive equations and ordinary cup
products suffice.

The input and arithmetic-cost assumptions are summarized in
Section~\ref{subsec:algorithm}.

\paragraph{Use of AI tools.}
An OpenAI large language model was used to assist literature searches,
algebraic and computational checks, and preparation of this manuscript.

\bigskip
\noindent\textbf{Oleg R. Musin}\\
School of Mathematical and Statistical Sciences\\
The University of Texas Rio Grande Valley, Brownsville, Texas, USA\\
\href{mailto:oleg.musin@utrgv.edu}{\texttt{oleg.musin@utrgv.edu}}

\end{document}